\ifdefined\ptexversion
  \documentclass[11pt,reqno,dvipdfmx]{amsart}
\else
  \documentclass[11pt,reqno]{amsart}
\fi
\usepackage[T1]{fontenc}
\usepackage{lmodern}
\ifdefined\pdfglyphtounicode
  \InputIfFileExists{glyphtounicode-cmr.tex}{}{}
\fi
\usepackage{amsmath,amssymb,amsthm}
\usepackage{tikz}
\usepackage{float}
\usetikzlibrary{decorations.pathreplacing}
\usepackage{needspace}
\usepackage{microtype}
\usepackage[a4paper,top=28mm,bottom=27mm,left=30mm,right=30mm,headsep=7mm]{geometry}
\usepackage[unicode,hidelinks]{hyperref}
\hypersetup{pdftitle={Neretin groups are C*-simple and have the unique trace property},pdfauthor={Taichi Kamagami},bookmarksnumbered=true}
\newtheorem{theorem}{Theorem}[section]
\newtheorem{lemma}[theorem]{Lemma}
\newtheorem{proposition}[theorem]{Proposition}
\theoremstyle{definition}
\newtheorem{definition}[theorem]{Definition}
\newtheorem{numberedremark}[theorem]{Remark}
\newtheorem{remark}{Remark}[theorem]
\newtheorem*{unnumremark}{Remark}
\theoremstyle{plain}
\newtheorem{corollary}[theorem]{Corollary}
\numberwithin{equation}{section}
\allowdisplaybreaks[1]
\newcommand{\notationhead}[1]{\par\addvspace{1.2\baselineskip}%
  \noindent\textbf{#1}\par\nobreak\medskip\noindent\ignorespaces}
\title[\texorpdfstring{$C^*$}{C*}-simplicity and the unique trace property]{Neretin groups are \texorpdfstring{$C^*$}{C*}-simple and\texorpdfstring{\\}{ }have the unique trace property}
\author{Taichi Kamagami}
\address{Department of Mathematics, Hokkaido University,
Sapporo 060-0810, Japan}
\email{kamagami.taichi.c0@elms.hokudai.ac.jp}
\date{}
\begin{document}
\begin{abstract}
For all integers \(d,k\geq2\), we prove that the reduced group
\(C^*\)-algebra of the Neretin group \(N_{d,k}\) is simple and that
its nonzero densely defined lower semicontinuous traces are the positive
scalar multiples of the Plancherel trace. The simplicity proof combines
compression by averaging projections with a coloring of the leaves of a finite
rooted tree. For the trace theorem, we use commuting local groups on
disjoint balls to show that every such trace vanishes on translates of
sufficiently small averaging projections away from the identity. 
\end{abstract}
\maketitle

\section{Introduction}\label{sec:intro}

A locally compact group \(G\) is called \emph{\(C^*\)-simple} if its
reduced group \(C^*\)-algebra \(C_\lambda^*(G)\) is simple.
In 1975, Powers~\cite{Powers} initiated the study of this property for
discrete groups and proved that the reduced \(C^*\)-algebra of the free
group on two generators is simple and has a unique tracial state.
For many years, no examples of nondiscrete \(C^*\)-simple groups were known.
De la Harpe asked whether
there exists even one second countable nondiscrete group with this
property \cite[Question~5]{deLaHarpe}. Suzuki constructed such
examples using discrete \(C^*\)-simple groups \cite{SuzukiElementary}.
He subsequently showed that every totally disconnected locally compact
group embeds as an open subgroup of a \(C^*\)-simple group
\cite[Theorem~3.1]{SuzukiLocal}.
Mukohara obtained further nondiscrete \(C^*\)-simple groups as relative
profinite completions of certain generalized Baumslag--Solitar groups
\cite[Theorem~4.3]{Mukohara}.

\begingroup
\setlength{\intextsep}{3pt}
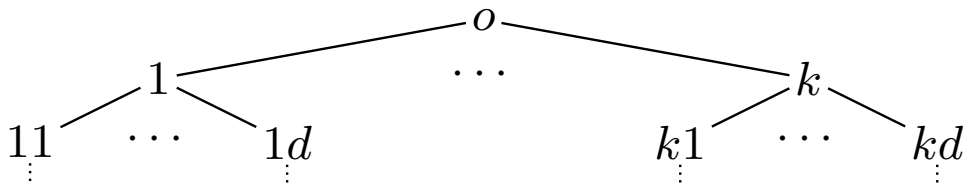
\begin{figure}[H]
\centering
\begin{tikzpicture}[x=1cm,y=1cm,
  every node/.style={font=\footnotesize,inner sep=.9pt},
  branch/.style={line width=.45pt}]
  \node (root) at (0,0) {$o$};
  \node (first) at (-2.15,-.39) {$1$};
  \node (last) at (2.15,-.39) {$k$};
  \node at (0,-.36) {$\cdots$};
  \draw[branch] (first)--(root)--(last);
  \foreach \word/\pos/\parent in {11/-3.00/first,1d/-1.30/first,k1/1.30/last,kd/3.00/last}{
    \node (child) at (\pos,-.81) {$\word$};
    \draw[branch] (\parent)--(child);
    \draw[branch,densely dotted] (child.south)--++(0,-.12);
  }
  \node at (-2.15,-.79) {$\cdots$};
  \node at (2.15,-.79) {$\cdots$};
\end{tikzpicture}
\caption{In \(T_{d,k}\), the root has \(k\) children and every other vertex has \(d\).}
\label{fig:general-tree}
\end{figure}
\endgroup

The Neretin group \(N_{d,k}\) is a locally compact group acting on the boundary of the rooted tree
\(T_{d,k}\) shown in Figure~\ref{fig:general-tree}. A \emph{tree} is a
connected undirected graph without cycles, and a rooted tree has a
distinguished vertex \(o\), its \emph{root}. A \emph{path} is a sequence
of distinct vertices, each joined to the next by an edge. In \(T_{d,k}\),
a path starting at \(o\) has \(k\) choices for its first edge and \(d\)
for each subsequent edge. The infinite paths starting at \(o\) form the
boundary of \(T_{d,k}\). Two such paths are close when they share a long
initial segment. The paths with a prescribed finite initial segment form
a ball. An element of \(N_{d,k}\) is a homeomorphism of the boundary
that rescales distances by a constant on some ball about each point.
The scale factor may vary from one ball to another.

Morando proved that the group von Neumann algebra of \(N_{d,k}\) is
a factor of type~\(\mathrm{II}_\infty\) \cite[Theorem~A]{Morando}.
In the introduction to the same paper, he noted that the simplicity of
\(C_\lambda^*(N_{d,k})\) remained an open problem. Our first result answers this question in the affirmative.

\medskip
\noindent\textbf{Theorem~\ref{thm:simplicity}.}
\textit{For all integers \(d,k\geq2\), the reduced group
\(C^*\)-algebra \(C_\lambda^*(N_{d,k})\) is simple.}
\medskip

Our second result concerns traces. For a discrete group, the canonical
trace on its reduced group \(C^*\)-algebra is a state. On a finite sum
of group elements it reads off the coefficient of the identity.
For a Neretin group, the corresponding object is the Plancherel trace.
It is unbounded, but it is finite on a dense ideal. Once a Haar measure
on the group is fixed, this trace has a specified normalization.

\medskip
\noindent\textbf{Theorem~\ref{thm:trace}.}
\textit{For all integers \(d,k\geq2\), every nonzero densely defined
lower semicontinuous trace on \(C_\lambda^*(N_{d,k})\) is a positive scalar
multiple of the Plancherel trace.}
\medskip

This is the unique trace property in the sense of Suzuki [19, Definition F]. The reduced group \(C^*\)-algebra has no tracial state (see also [10, Theorem 1]). 

\ifnum\value{page}=1\relax
  \newpage
\else
  \medskip
\fi
\Needspace{6\baselineskip}
\noindent\textbf{Acknowledgments.}
I thank my advisor, Professor Yuhei Suzuki, for sharing with me the
question that motivated this work. I also thank him for reading the manuscript carefully.

\smallskip
\noindent\textbf{AI statement.}
Astra-6.2 generated the proofs presented in this paper. The author
has checked the proofs and takes full responsibility for the mathematical
content of the paper. The author also used Astra-6.2 to help write
the paper in English.

\section{Preliminaries}\label{sec:notation}

\notationhead{Definition of the Neretin group}
We first introduce the notions needed to define the Neretin group
\(N_{d,k}\) in Definition~\ref{def:leaf-pairs}.

The \hyperlink{notation-index}{notation index} at the end of this section
points to the definitions of the symbols used below.

\begin{definition}[Trees and roots]
A \emph{tree} is a connected undirected graph without cycles.
A \emph{rooted tree} is a pair \((T,o)\), where \(T\) is a tree and
\(o\) is a distinguished vertex of \(T\), called the \emph{root}.
\end{definition}

\begin{definition}[The tree \(T_{d,k}\) and its boundary]\label{def:tree-boundary}
Fix integers \(d,k\geq 2\) and write \(\Sigma_j=\{1,\ldots,j\}\).
The vertices of \(T_{d,k}\) are finite words. Its root \(o\)
is the empty word, and its vertex set is
\[
 V(T_{d,k})=\{o\}\sqcup
 \bigsqcup_{n\geq1}\bigl(\Sigma_k\times\Sigma_d^{\,n-1}\bigr),
 \qquad \Sigma_d^0=\{o\}.
\]
The \emph{depth} of a word \(u\) is its length \(|u|\). Write
\(V_n=\{u\in V(T_{d,k}):|u|=n\}\) for the \(n\)th \emph{generation},
so \(V_0=\{o\}\). For a nonroot word \(a_1\cdots a_n\), we call
\(a_1\cdots a_{n-1}\) its \emph{parent}, with the empty prefix interpreted
as \(o\). The parent map is
\[
 \mathrm{Pa}:V_n\longrightarrow V_{n-1},\qquad
 a_1\cdots a_n\longmapsto a_1\cdots a_{n-1}
 \quad(n\geq1).
\]
We use the same symbol \(\mathrm{Pa}\) at every depth and extend it to a
self-map of \(V(T_{d,k})\) by setting \(\mathrm{Pa}(o)=o\).
The edges join each nonroot word to its parent.
Writing \(ui\) for the word obtained by appending \(i\) to \(u\), we have
\[
 \operatorname{Ch}(o)=\{i:i\in\Sigma_k\},\qquad
 \operatorname{Ch}(u)=\{ui:i\in\Sigma_d\}\quad(u\ne o),
\]
where \(\operatorname{Ch}(u)\) is the set of \emph{children} of \(u\).
A vertex \(v\) is a \emph{descendant} of \(u\) at distance \(s\geq0\)
if \(v\) starts with \(u\) and \(|v|-|u|=s\).
\par\Needspace{13\baselineskip}
\noindent Figure~\ref{fig:tree-children} illustrates the children and descendants.

\begin{figure}[H]
\centering
\setlength{\fboxsep}{6pt}
\setlength{\fboxrule}{.35pt}
\fbox{%
\begin{tikzpicture}[x=1cm,y=.69cm,every node/.style={font=\small,inner sep=1.4pt},
                     branch/.style={line width=.45pt},subtree/.style={line width=.95pt}]
  \node (o) at (0,0) {$o$};
  \node (a) at (-3,-1) {$1$};
  \node (b) at (0,-1) {$2$};
  \node (c) at (3,-1) {$3$};
  \node (aa) at (-3.6,-2) {$11$};
  \node (ab) at (-2.4,-2) {$12$};
  \node (ba) at (-.82,-2) {$21$};
  \node (bb) at (.82,-2) {$22$};
  \node[draw,circle,inner sep=.4pt] (ca) at (2.4,-2) {$31$};
  \node[draw,circle,inner sep=.4pt] (cb) at (3.6,-2) {$32$};
  \node (baa) at (-1.29,-3) {$211$};
  \node (bab) at (-.43,-3) {$212$};
  \node (bba) at (.43,-3) {$221$};
  \node (bbb) at (1.29,-3) {$222$};
  \draw[branch] (o) -- (a) (o) -- (b) (o) -- (c)
    (a) -- (aa) (a) -- (ab) (c) -- (ca) (c) -- (cb);
  \draw[subtree] (b) -- (ba) (b) -- (bb) (ba) -- (baa)
    (ba) -- (bab) (bb) -- (bba) (bb) -- (bbb);
  \node[anchor=west,font=\footnotesize] at (3.43,-1)
    {$31$ and $32$ are the children of $3$.};
  \draw[decorate,decoration={brace,amplitude=3.6pt,aspect=.70},line width=.5pt]
    (1.78,-1.35) -- (1.78,-3.33)
    node[pos=.70,right=5pt,font=\footnotesize] {descendants of $2$};
\end{tikzpicture}%
}
\caption{Children and descendants in \(T_{2,3}\).}
\label{fig:tree-children}
\end{figure}
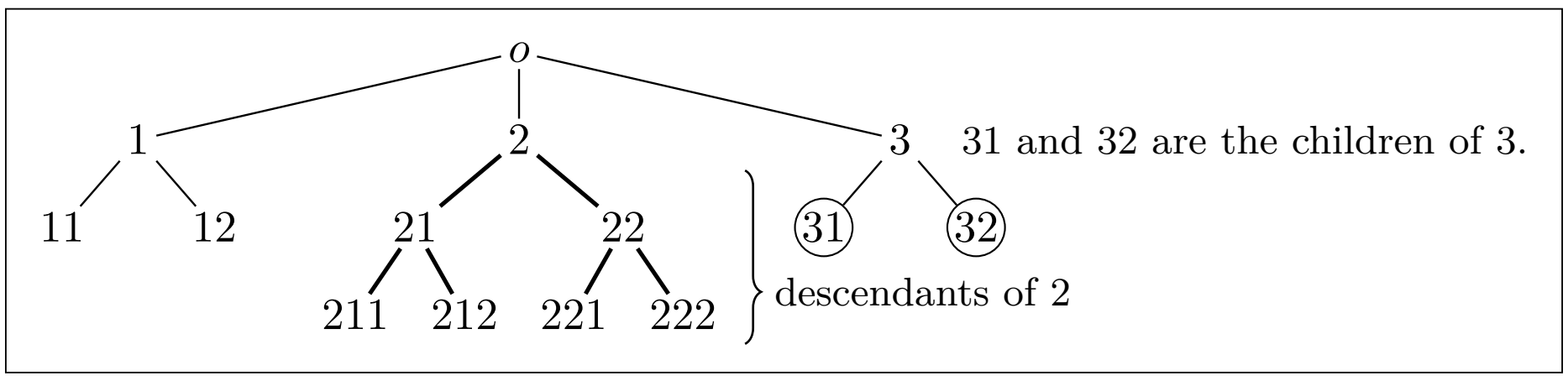

The ordinary rooted \(d\)-ary tree has vertex set
\(W_d=\bigcup_{m\geq0}\Sigma_d^m\), with root \(o\).
The boundaries of \(T_{d,k}\) and the ordinary \(d\)-ary tree consist
of the infinite words in \(X:=\partial T_{d,k}=\Sigma_k\times Z\) and
\(Z:=\Sigma_d^{\mathbb N}\), respectively.
For a nonroot word \(u\), the \emph{boundary ball} \([u]=\{uz:z\in Z\}\)
consists of the infinite words with prefix \(u\). We define the depth of \([u]\) to be \(|u|\) and call the balls \([ui]\) (\(i\in\Sigma_d\)) its children.
On \(Z\) we also allow \([o]=Z\), whose children are \([i]\)
for \(i\in\Sigma_d\). These balls form a clopen basis
for the product topology. The depth partitions of \(X\) and \(Z\) are
\[
 \mathcal{D}_n:=\{[u]:u\in V_n\}\quad(n\geq1),\qquad
 \mathcal{D}_m^{(0)}:=\{[w]:w\in\Sigma_d^m\}\quad(m\geq0).
\]
They have \(kd^{\,n-1}\) and \(d^m\) members, respectively.
\end{definition}

\begin{unnumremark}
The boundary \(Z\) is just \(X\) in the case \(k=d\). 
We use separate symbols only to make the later proofs easier to follow. 
In the rest of the preliminaries, “\(X\) or \(Z\)” simply means 
that the same definition or statement applies to either boundary.
\end{unnumremark}

\begin{definition}[Rooted automorphisms]
Let \(\operatorname{Sym}(V(T_{d,k}))\) denote the group of all
bijections of the vertex set \(V(T_{d,k})\) onto itself.
The \emph{rooted automorphism group} of \(T_{d,k}\) is
\[
 \operatorname{Aut}(T_{d,k},o)
 :=\{\varphi\in\operatorname{Sym}(V(T_{d,k})):
               \mathrm{Pa}\circ\varphi=\varphi\circ\mathrm{Pa}\}.
\]
\end{definition}

\begin{numberedremark}[Preservation of depth]
Every rooted automorphism fixes \(o\), the only fixed point of \(\mathrm{Pa}\).
The depth of \(u\) is the least \(n\geq0\) such that \(\mathrm{Pa}^n(u)=o\).
Since \(\mathrm{Pa}^n(\varphi(u))=\varphi(\mathrm{Pa}^n(u))\), the same
least \(n\) gives the depth of \(\varphi(u)\).
\end{numberedremark}

\begin{numberedremark}[The ordinary rooted \(d\)-ary tree]\label{rem:ordinary-tree}
For the ordinary rooted \(d\)-ary tree \(T_{d,d}\), put
\(U:=\operatorname{Aut}(T_{d,d},o)\).
Its depth-\(n\) vertices are
the words in \(\Sigma_d^n\). The restrictions of \(\alpha\in U\)
are permutations \(\alpha_n\in\operatorname{Sym}(\Sigma_d^n)\)
that satisfy
\[
 \mathrm{Pa}(\alpha_{n+1}(ui))=\alpha_n(u)
 \qquad(n\geq0,\ u\in\Sigma_d^n,\ i\in\Sigma_d).
\]
Conversely, any such family defines a rooted automorphism by
\(\alpha(u)=\alpha_n(u)\) for \(|u|=n\).
Indeed, for \(z\in Z\), write \(z|_n\) for its length-\(n\) prefix.
The compatible prefixes
\[
  (\alpha z)|_n=\alpha_n(z|_n)\qquad(n\geq0)
\]
define the induced action of \(\alpha\) on \(Z\) by a homeomorphism.

\end{numberedremark}

\begin{definition}[Leaf partitions]\label{def:leaves}
Let \(Y=X\) or \(Z\), and let \(u_1,\ldots,u_m\), with \(m\geq1\), be
words labeling boundary balls in \(Y\).
The family \(P\) is a \emph{leaf partition} of \(Y\) if
\[
 P=\{[u_1],\ldots,[u_m]\},\qquad
 [u_i]\cap[u_j]=\varnothing\quad(1\leq i<j\leq m),\qquad
 Y=\bigsqcup_{i=1}^{m}[u_i].
\]
The balls \([u_i]\) are called the \emph{leaves} of \(P\).
The words \(u_1,\ldots,u_m\), together with all their prefixes, form
a finite rooted tree whose leaves are precisely \(u_1,\ldots,u_m\).
For example, for \(Y=\partial T_{2,2}\), the partition
\[
                   P=\{[11],[12],[21],[22]\}
\]
corresponds to the tree in Figure~\ref{fig:depth-two-leaves}.

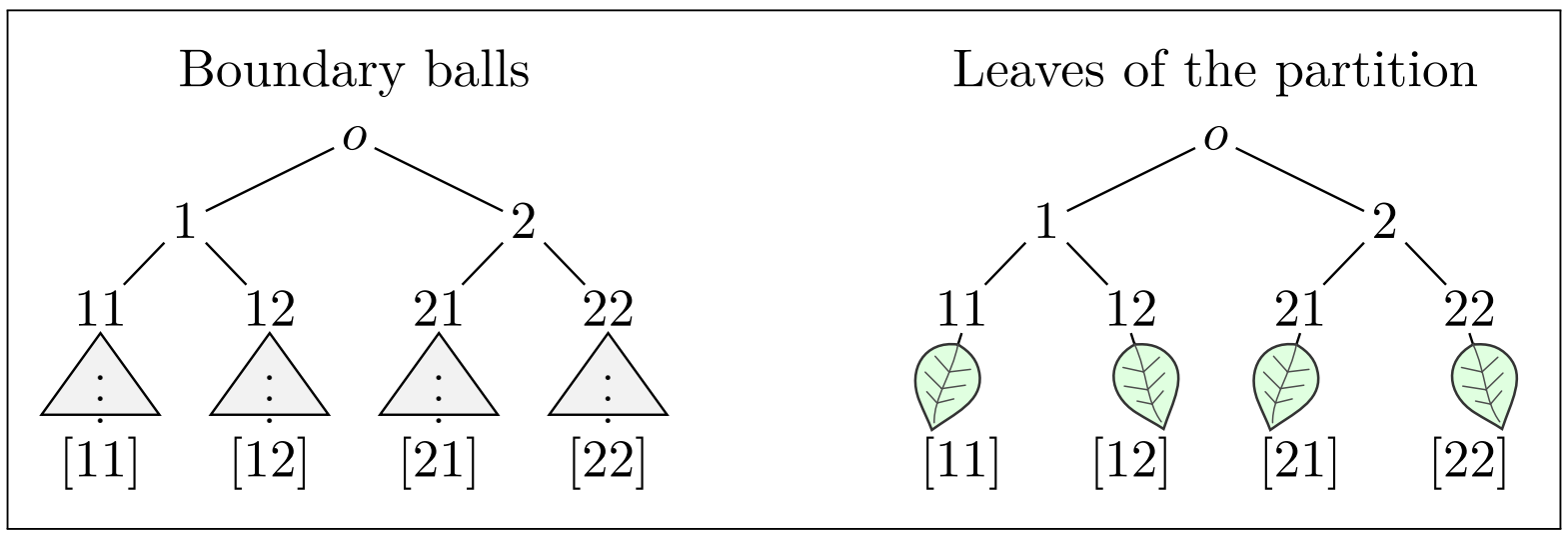
\begin{figure}[H]
\centering
\setlength{\fboxsep}{6pt}
\setlength{\fboxrule}{.35pt}
\fbox{%
\begin{tikzpicture}[x=1cm,y=1cm,
  every node/.style={font=\small,inner sep=1.2pt},
  branch/.style={line width=.45pt},
  leaf outline/.style={draw=black!80,fill=green!12!white,line width=.48pt},
  vein/.style={draw=black!70,line width=.28pt,line cap=round}]
  \foreach \panel/\shift in {0/0,1/5.7}{
    \begin{scope}[xshift=\shift cm]
      \ifnum\panel=0\relax
        \node at (0,.43) {Boundary balls};
      \else
        \node at (0,.43) {Leaves of the partition};
      \fi
      \node (root) at (0,0) {$o$};
      \node (one) at (-1.12,-.55) {$1$};
      \node (two) at (1.12,-.55) {$2$};
      \draw[branch] (one)--(root)--(two);
      \foreach \word/\position/\parent/\tilt in
        {11/-1.68/one/-18,12/-.56/one/18,21/.56/two/-18,22/1.68/two/18}{
        \node (tip) at (\position,-1.13) {$\word$};
        \draw[branch] (\parent)--(tip);
        \ifnum\panel=0\relax
          \draw[branch,fill=black!5] (tip.south) -- ++(-.39,-.54)
            -- ++(.78,0) -- cycle;
          \node[font=\scriptsize] at (\position,-1.62) {$\vdots$};
        \else
          \begin{scope}[shift={(tip.south)},rotate=\tilt]
            \draw[branch] (0,0) -- (0,-.09);
            \path[leaf outline] (0,-.08)
              .. controls (-.22,-.12) and (-.27,-.34) .. (-.13,-.51)
              .. controls (-.08,-.57) and (-.03,-.62) .. (.01,-.67)
              .. controls (.12,-.52) and (.27,-.39) .. (.20,-.23)
              .. controls (.16,-.14) and (.09,-.10) .. cycle;
            \draw[vein] (0,-.08) .. controls (.025,-.28) and (-.045,-.46) .. (.01,-.62);
            \draw[vein] (0,-.27) -- (-.12,-.20) (0,-.27) -- (.13,-.21)
                         (-.012,-.39) -- (-.15,-.32) (-.012,-.39) -- (.13,-.32)
                         (-.012,-.49) -- (-.10,-.44) (-.012,-.49) -- (.085,-.43);
          \end{scope}
        \fi
        \node at (\position,-2.15) {$[\word]$};
      }
    \end{scope}
  }
\end{tikzpicture}%
}
\caption{The four balls \([11],[12],[21],[22]\) partition the binary
boundary \(Z\). Each triangle on the left represents all infinite
continuations of a word \(u\). The corresponding leaf on the right
represents the same ball \([u]\).}
\label{fig:depth-two-leaves}
\end{figure}

\Needspace{14\baselineskip}
An \emph{elementary refinement} replaces one leaf by all its children,
as in Figure~\ref{fig:elementary-refinement}.
The descendants of a ball \([u]\) at distance \(s\geq0\) are the balls
\([uw]\) with \(w\in\Sigma_d^s\).
\end{definition}

\begin{figure}[H]
\centering
\setlength{\fboxsep}{6pt}
\setlength{\fboxrule}{.35pt}
\fbox{%
\begin{tikzpicture}[x=1cm,y=1cm,
  every node/.style={font=\small,inner sep=1.5pt},
  branch/.style={line width=.45pt},
  selected/.style={draw=black!70,fill=green!12!white,
                   rounded corners=2pt,inner xsep=3pt,inner ysep=2pt}]
  \foreach \stage/\shift in {0/0,1/6.8}{
    \begin{scope}[xshift=\shift cm]
      \node (root) at (0,0) {$o$};
      \node (one) at (-1.15,-.51) {$1$};
      \node (two) at (1.15,-.51) {$2$};
      \draw[branch] (one)--(root)--(two);
      \foreach \word/\position/\parent in
        {11/-1.72/one,21/.58/two,22/1.72/two}{
        \node (tip) at (\position,-1.05) {$[\word]$};
        \draw[branch] (\parent)--(tip);
      }
      \ifnum\stage=0\relax
        \node[selected] (split) at (-.58,-1.05) {$[12]$};
      \else
        \node (split) at (-.58,-1.05) {$12$};
        \node[selected] (l) at (-1.17,-1.67) {$[121]$};
        \node[selected] (r) at (.01,-1.67) {$[122]$};
        \draw[branch] (l)--(split)--(r);
      \fi
      \draw[branch] (one)--(split);
    \end{scope}
  }
  \draw[->,line width=.55pt] (2.36,-.67) -- (4.44,-.67)
    node[midway,above,font=\footnotesize] {refine $[12]$};
\end{tikzpicture}%
}
\caption{An elementary refinement of the partition in
Figure~\ref{fig:depth-two-leaves}. The leaf \([12]\) splits into its
two children, \([121]\) and \([122]\).}
\label{fig:elementary-refinement}
\end{figure}
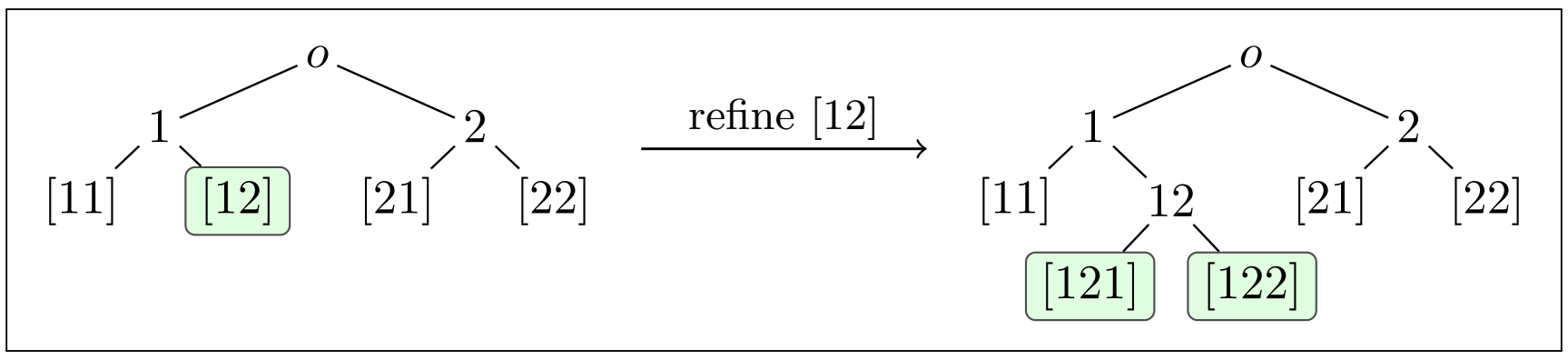
We are now ready to define the Neretin group \(N_{d,k}\).
\begin{definition}[The Neretin group]\label{def:leaf-pairs}
The \emph{Neretin group} \(G=N_{d,k}\) consists of the homeomorphisms
\(g:X\to X\) for which there exist leaf partitions \(P,Q\) of \(X\),
a bijection \(\beta:P\to Q\), and automorphisms \(\alpha_u\in U\),
\([u]\in P\), such that
\[
       g(uz)=v\,\alpha_u(z)
       \qquad\bigl([u]\in P,\ \beta([u])=[v],\ z\in Z\bigr).
\]
The group law is composition. Applying the same definition to the
boundary \(Z\) gives the one-ball group \(G^{(0)}\). A \emph{leaf pair} consists of the source leaf
\([u]\) and its image leaf \([v]\); the \emph{suffix-preserving
prefix replacement} between them is \(uz\mapsto vz\).
\end{definition}

This is the boundary description of the almost automorphisms of
\(T_{d,k}\) \cite[\S4.1]{CLBM}. Leaf pairs may be refined by
matching children using \(\alpha_u\). Separating the first letter
of \(Z\) identifies \(G^{(0)}\) with \(N_{d,d}\).

\par
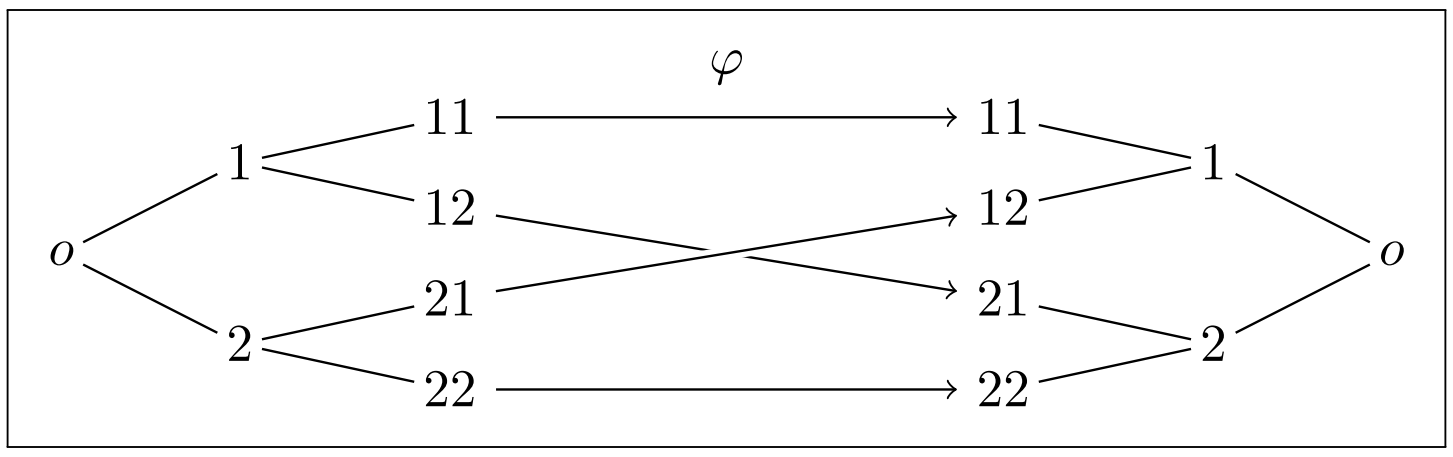
\begin{figure}[H]
\centering
\setlength{\fboxsep}{6pt}
\setlength{\fboxrule}{.35pt}
\fbox{%
\begin{tikzpicture}[x=1cm,y=.60cm,every node/.style={font=\small,inner sep=1.5pt},
                     branch/.style={line width=.45pt},
                     match/.style={->,shorten <=2pt,shorten >=2pt,line width=.45pt}]
  \foreach \side/\dir in {L/-1,R/1}{
    \node (\side-root) at ({4.4*\dir},0) {$o$};
    \node (\side-1) at ({3.22*\dir},1) {$1$};
    \node (\side-2) at ({3.22*\dir},-1) {$2$};
    \foreach \word/\level/\parent in {11/1.5/1,12/.5/1,21/-.5/2,22/-1.5/2}{
      \node (\side-\word) at ({1.83*\dir},\level) {$\word$};
      \draw[branch] (\side-\parent) -- (\side-\word);
    }
    \draw[branch] (\side-root) -- (\side-1) (\side-root) -- (\side-2);
  }
  \node at (0,2.05) {$\varphi$};
  \draw[match] (L-11) -- (R-11);
  \draw[match] (L-22) -- (R-22);
  \draw[match] (L-12) -- (R-21);
  \draw[match,preaction={draw=white,line width=2.5pt,-}] (L-21) -- (R-12);
\end{tikzpicture}%
}
\caption{The arrows between the two trees give the leaf correspondence.
An arrow from \(u\) to \(v\) means that \(uz\) is sent to \(vz\) for every
\(z\in Z\).}
\label{fig:binary-leaf-transposition}
\end{figure}

\smallskip
\Needspace{5\baselineskip}
\noindent\textbf{Example.}
On the binary boundary \(Z=\{1,2\}^{\mathbb N}\), take the four
depth-two balls as both the source and target partitions.
The permutation in Figure~\ref{fig:binary-leaf-transposition} interchanges
\([12]\) and \([21]\) and fixes \([11]\) and \([22]\). Preserving the suffix on each ball gives
\[
 \begin{aligned}
  \varphi(11z)&=11z, &\qquad \varphi(12z)&=21z,\\
  \varphi(21z)&=12z, &       \varphi(22z)&=22z
 \end{aligned}
 \qquad(z\in Z).
\]

\par\Needspace{5\baselineskip}
\noindent Taking \(\alpha_u=\mathrm{id}\) on every leaf in
Definition~\ref{def:leaf-pairs} gives \(\varphi\in N_{2,2}\).
If a rooted automorphism \(h\) induced \(\varphi\), then
\(h(11)=11\) and \(h(12)=21\) by its action on the depth-two balls.
Since \(\mathrm{Pa}(11)=\mathrm{Pa}(12)=1\), preservation of parents would give a contradiction
\[
 h(1)=\mathrm{Pa}(h(11))=\mathrm{Pa}(11)=1,
 \qquad
 h(1)=\mathrm{Pa}(h(12))=\mathrm{Pa}(21)=2.
\]
Thus \(\varphi\in N_{2,2}\setminus\operatorname{Aut}(T_{2,2},o)\).

\notationhead{Level subgroups and the Neretin topology}
We first define the level subgroups that determine the topology of the Neretin group.

\begin{definition}[Level subgroups]\label{def:level-subgroups}
Let \(Y=X\) or \(Z\), and let \(\mathcal F\) be a finite family of
pairwise disjoint balls in \(Y\).
The ambient Neretin group is \(G\) if \(Y=X\) and \(G^{(0)}\) if \(Y=Z\).
Let \(K_{\mathcal F}\) be the subgroup of the ambient Neretin group whose
elements fix \(Y\setminus\bigcup_{[u]\in\mathcal F}[u]\) pointwise and act on each
\([u]\in\mathcal F\) by
\[
                 uz\longmapsto u\alpha_u(z)
               \qquad(z\in Z,\ \alpha_u\in U),
\]
where the automorphisms \(\alpha_u\) are chosen independently. For
\(\sigma\in\operatorname{Sym}(\mathcal F)\), let \(s_\sigma\) send
\(uz\) to \(vz\) whenever \(\sigma([u])=[v]\), and fix
\(Y\setminus\bigcup_{[u]\in\mathcal F}[u]\) pointwise. Set
\[
 S_{\mathcal F}=\{s_\sigma:\sigma\in\operatorname{Sym}(\mathcal F)\},
 \qquad J(\mathcal F)=K_{\mathcal F}\rtimes S_{\mathcal F}.
\]
The semidirect product is internal: \(S_{\mathcal F}\) normalizes
\(K_{\mathcal F}\) by permuting the balls, and their intersection is trivial.
For the depth partitions define
\[
 K_n:=K_{\mathcal{D}_n},\quad O_n:=J(\mathcal{D}_n)\quad(n\geq1),
 \qquad
 K_m^{(0)}:=K_{\mathcal{D}_m^{(0)}},\quad O_m^{(0)}:=J(\mathcal{D}_m^{(0)})\quad(m\geq0).
\]
In particular, \(O_1=\operatorname{Aut}(T_{d,k},o)\), and
\[
 K_n=\{a\in\operatorname{Aut}(T_{d,k},o):
               a(u)=u\text{ for every }u\in V_n\}.
\]
\end{definition}

For \(n\geq1\) we have \(K_{n+1}\subseteq K_n\) and
\(O_n\subseteq O_{n+1}\). The first inclusion follows by taking parents.
For the second, a rooted isomorphism between two depth-\(n\) balls
maps their children bijectively by rooted isomorphisms. This also gives
\(U\subseteq O_m^{(0)}\) for every \(m\geq0\).

The following proposition specifies the topology and its basic properties.

\begingroup
\let\standardpropositionhead\thmhead
\renewcommand{\thmhead}[3]{%
  \standardpropositionhead{#1}{#2\ \textnormal{%
    \cite[Proposition~4.4 and Remark~4.8]{LeBoudecCompact}, \cite[\S1.6]{Morando}}}{#3}}
\begin{proposition}[Neretin topology]\label{prop:neretin-topology}
There is a unique group topology on \(N_{d,k}\) in which
\(\{K_n:n\geq1\}\) is a neighborhood basis at the identity.
With this topology, \(N_{d,k}\) is a second countable, totally disconnected locally
compact Hausdorff group, and \(K_n\) and \(O_n\) are compact open
for every \(n\geq1\).
\end{proposition}
\endgroup

The boundary action map
\[
 N_{d,k}\times X\longrightarrow X,\qquad (g,x)\longmapsto gx,
\]
is continuous.

\hypertarget{notation-local-groups}{}\notationhead{Subgroups used in the proofs}
We introduce the subgroups that will be used in the proofs.
Readers may skip this part on a first reading and use the
\hyperlink{notation-index}{notation index} at the end of this section
to look up each definition as needed.

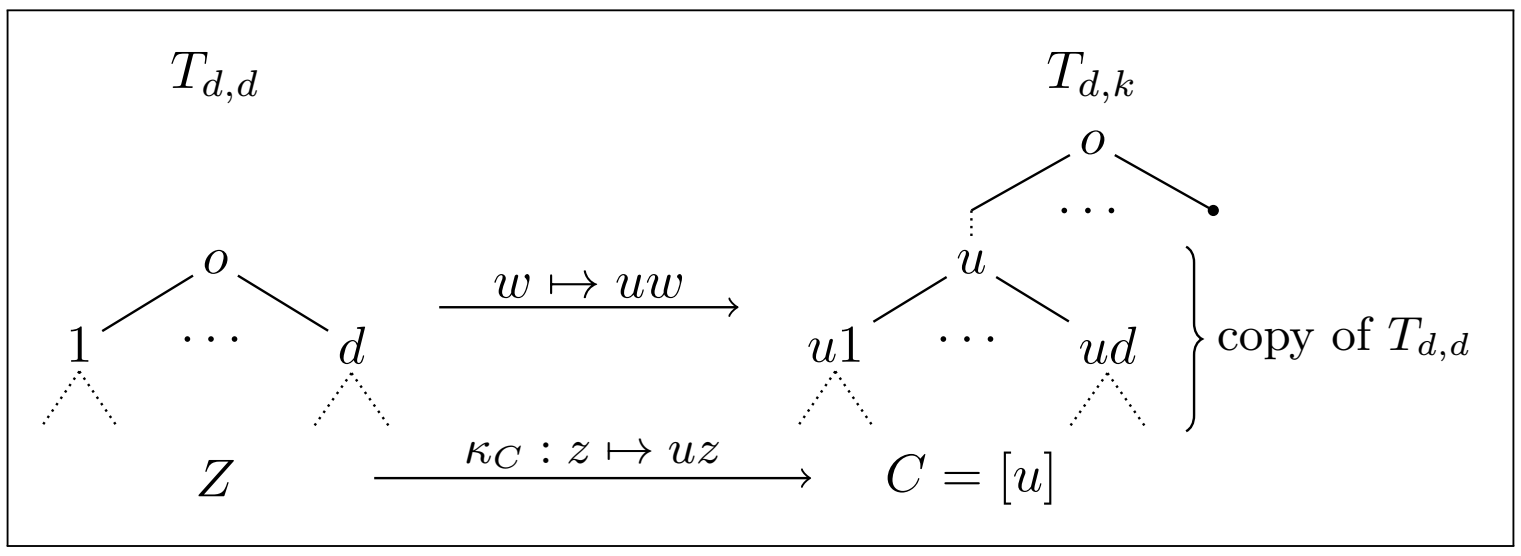
\begin{figure}[H]
\centering
\setlength{\fboxsep}{6pt}
\setlength{\fboxrule}{.35pt}
\fbox{%
\begin{tikzpicture}[x=1cm,y=1cm,
  every node/.style={font=\small,inner sep=1.6pt},
  branch/.style={line width=.45pt}, continuation/.style={branch,densely dotted}]
  \node at (0,1.22) {$T_{d,d}$};
  \node at (5.8,1.22) {$T_{d,k}$};
  \node (root) at (5.8,.79) {$o$};
  \coordinate (left-branch) at (5,.34);
  \coordinate (right-branch) at (6.6,.34);
  \draw[branch] (left-branch)--(root)--(right-branch);
  \fill (right-branch) circle[radius=1.05pt];
  \node at (5.8,.33) {$\cdots$};

  \foreach \side/\offset/\prefix/\top in {L/0/{}/{o},R/5/{u}/{u}}{
    \begin{scope}[xshift=\offset cm]
      \node (\side-top) at (0,0) {$\top$};
      \node (\side-first) at (-.90,-.55) {$\prefix 1$};
      \node (\side-last) at (.90,-.55) {$\prefix d$};
      \node at (0,-.52) {$\cdots$};
      \draw[branch] (\side-first)--(\side-top)--(\side-last);
      \foreach \child/\pos in {first/-.90,last/.90}{
        \draw[continuation] (\side-\child.south)--({\pos-.25},-1.09)
                            (\side-\child.south)--({\pos+.25},-1.09);
      }
    \end{scope}
  }
  \draw[continuation] (left-branch)--(R-top);
  \draw[->,branch] (1.48,-.30)--(3.46,-.30)
    node[midway,above] {$w\mapsto uw$};
  \draw[decorate,decoration={brace,amplitude=3pt},line width=.45pt]
    (6.42,.10)--(6.42,-1.12)
    node[midway,right=4pt,font=\footnotesize] {copy of $T_{d,d}$};
  \node at (0,-1.43) {$Z$};
  \node at (5,-1.43) {$C=[u]$};
  \draw[->,branch] (1.05,-1.43)--(3.94,-1.43)
    node[midway,above,font=\footnotesize] {$\kappa_C:z\mapsto uz$};
\end{tikzpicture}%
}
\caption{The subtree rooted at \(u\) is a copy of \(T_{d,d}\).
The map \(w\mapsto uw\) on its vertices induces
\(\kappa_C:z\mapsto uz\) from \(Z\) onto \(C=[u]\).}
\label{fig:local-ball-coordinates}
\end{figure}

Recall that \(X=\partial T_{d,k}\) is the space of infinite paths
starting at the root \(o\).
For a clopen set \(Y\subseteq X\), put
\(G_Y=\{g\in G:g|_{X\setminus Y}=\mathrm{id}\}\).
By continuity of the boundary action, \(G_Y\) is closed.
Groups supported in disjoint clopen sets commute. For a ball \(C=[u]\),
the subtree rooted at \(u\) is a copy of \(T_{d,d}\). Its boundary
chart is \(\kappa_C:Z\to C\), \(z\mapsto uz\)
(Figure~\ref{fig:local-ball-coordinates}). In these coordinates,
the action of \(t\in G^{(0)}\cong N_{d,d}\) extends to \(X\) by
\[
 \iota_C:G^{(0)}\longrightarrow G,\qquad
 \iota_C(t)(x)=
 \begin{cases}
   \kappa_C t\kappa_C^{-1}(x), & x\in C,\\
   x, & x\in X\setminus C.
 \end{cases}
\]

The image of \(\iota_C\) is \(G_C\). Indeed, each \(g\in G_C\) preserves \(C\), and we
may refine its leaf pairs so that each source and target leaf lies in
\(C\) or in its complement. Removing the prefix \(u\) on the leaves
in \(C\) gives the element of \(G^{(0)}\) corresponding to \(g\).
Put \(U_C=\iota_C(U)\). We use the same constructions on \(Z\) with
ambient group \(G^{(0)}\).

Let \(\mathcal F\) be a finite family of pairwise disjoint balls in
\(X\) or \(Z\). With the notation of Definition~\ref{def:level-subgroups},
we have
\[
 K_{\mathcal F}=\prod_{B\in\mathcal F}U_B,\qquad
 s_\sigma U_B s_\sigma^{-1}=U_{\sigma(B)}
 \quad(B\in\mathcal F,\ \sigma\in\operatorname{Sym}(\mathcal F)).
\]
The product is internal since the factors have disjoint supports.

For \(C=[u]\), comparison of levels in the two coordinate systems gives
\[
 \iota_C(K_m^{(0)})=G_C\cap K_{|u|+m}\qquad(m\geq1).
\]
These subgroups form neighborhood bases on the two sides, so
\(\iota_C:G^{(0)}\to G_C\) is a topological isomorphism. In particular,
\(U_C\) is compact in \(G\) and open in \(G_C\). For a proper ball
\(C\), every \(K_n\) contains a nonidentity rooted automorphism
supported in a ball of depth at least \(n\) outside \(C\).
Thus neither \(G_C\) nor \(U_C\) is open in \(G\).

\Needspace{7\baselineskip}
\begin{definition}[Uniform boundary measure]\label{def:boundary-measure}
Let \(\mu\) be the product probability measure on
\(X=\Sigma_k\times\Sigma_d^{\mathbb N}\) that is uniform in every
coordinate. Write \(\mu_0\) for the uniform product probability measure
on \(Z=\Sigma_d^{\mathbb N}\). For a word \(u\) of length \(n\geq1\)
in \(T_{d,k}\) and a word \(w\in\Sigma_d^m\), respectively,
\[
 \mu([u])=\frac{1}{kd^{\,n-1}},\qquad
 \mu_0([w])=\frac{1}{d^m}.
\]
\end{definition}

\begin{numberedremark}[The measure stabilizer]\label{rem:measure-stabilizer}
As in \cite[proof of Proposition~4.7]{CLBM}, the stabilizer of the
uniform boundary measure is
\[
 O:=\bigcup_{n\geq1}O_n=\{g\in G:g_*\mu=\mu\}.
\]
Each \(O_n\) permutes balls of equal measure and acts on their
suffixes by rooted automorphisms preserving \(\mu_0\). Conversely,
if \(g\) preserves \(\mu\), every leaf pair \([u]\mapsto[v]\) of \(g\)
satisfies \(\mu([u])=\mu([v])\), hence \(|u|=|v|\). Refining all
pairs to the greatest leaf depth \(n\) gives \(g\in O_n\).
Thus \(O\) is open and closed and \(G/O\) is discrete. The same measure argument on \(Z\) gives
\(O^{(0)}:=\bigcup_{m\geq0}O_m^{(0)}
   =\{g\in G^{(0)}:g_*\mu_0=\mu_0\}\).
\end{numberedremark}

\notationhead{Averaging projections and weak containment}
Let \(\lambda_L\) be the left regular representation of a locally
compact group \(L\) with left Haar measure \(dg\). All group
representations below are strongly continuous and unitary, and
representations of group \(C^*\)-algebras are nondegenerate.

\begin{definition}[Averaging projection]\label{def:haar-projection}
Let \(J\leq L\) be a compact subgroup and \(m_J\) its Haar probability
measure. The \emph{averaging projection} of \(J\) in the left regular
representation is \(p_J=\lambda_L(m_J)\). In a unitary representation
\(\pi\) on \(\mathcal H\), the corresponding projection is
\[
 \pi(m_J)\xi=\int_J \pi(g)\xi\,dm_J(g)
 \qquad(\xi\in\mathcal H).
\]
It is the orthogonal projection onto the subspace \(\mathcal H^J\) of
\(J\)-fixed vectors. If \(J\) is compact open, then
\[
 p_J=\lambda_L(1_J/\operatorname{vol}(J))\in C_\lambda^*(L).
\]
Here \(1_J\) denotes the indicator function of \(J\), and \(\operatorname{vol}(J)=\int_J dg\).
We call \(p_J C_\lambda^*(L)p_J\) the associated \emph{Haar corner}.
\end{definition}

Weak containment \(\pi\prec\lambda_L\) is equivalent to
\(\|\pi(f)\|\leq\|\lambda_L(f)\|\) for every \(f\in C_c(L)\)
\cite[Theorem~F.4.4]{BHV}. In this case \(\pi\) integrates to a
representation of \(C_\lambda^*(L)\). We use its canonical extension to
the multiplier algebra when applying it to group unitaries.

\Needspace{8\baselineskip}
\begin{lemma}[Restriction to a ball]\label{lem:restriction}
Let \(B\) be a ball in \(X\) and \(\pi\prec\lambda_G\). Then
\[
                  \pi\circ\iota_B\prec\lambda_{G^{(0)}}.
\]
The same holds for a ball in \(Z\) and a representation weakly
contained in \(\lambda_{G^{(0)}}\).
\end{lemma}
\begin{proof}
For any closed subgroup \(H\leq G\), restriction preserves weak containment,
and \cite[Proposition~F.1.10]{BHV} gives
\(\pi|_H\prec\lambda_G|_H\prec\lambda_H\). Take \(H=G_B\) and pull
back along the topological isomorphism \(\iota_B:G^{(0)}\to G_B\).
The argument on \(Z\) is identical.
\end{proof}

\begin{lemma}[Hartman and Kalantar {\cite[after Definition~3.10]{HK}}]\label{lem:ucp}
Let \(\sigma\) and \(\pi\) be continuous unitary representations of a
second countable locally compact group \(L\). If \(\sigma\prec\pi\), there
is a unital completely positive map
\(\Psi:B(\mathcal H_\pi)\to B(\mathcal H_\sigma)\) such that
\[
 \Psi\bigl(\pi(g)T\pi(g)^*\bigr)=\sigma(g)\Psi(T)\sigma(g)^*
 \qquad(g\in L,\ T\in B(\mathcal H_\pi)).
\]
\end{lemma}

\par\addvspace{\baselineskip}
\noindent\begin{minipage}{\linewidth}
\hypertarget{notation-index}{}\notationhead{Notation}
\small\renewcommand{\arraystretch}{1.14}
\begin{tabular}{@{}p{.39\linewidth}@{\hspace{.025\linewidth}}p{.58\linewidth}@{}}
\textbf{Symbol} & \textbf{Where defined} \\ \hline
\(X,\ Z,\ \mathcal{D}_n,\ \mathcal{D}_m^{(0)}\) & Definition~\ref{def:tree-boundary} \\
\(G=N_{d,k},\ G^{(0)}\cong N_{d,d}\) & Definition~\ref{def:leaf-pairs} and the paragraph following it \\
\(U\) & Remark~\ref{rem:ordinary-tree} \\
\(G_Y,\ \kappa_C,\ \iota_C,\ G_C,\ U_C\) & Section~\ref{sec:notation}, \hyperlink{notation-local-groups}{opening paragraphs of \emph{Subgroups used in the proofs}} \\
\(K_{\mathcal F},\ S_{\mathcal F},\ J(\mathcal F)\) & Definition~\ref{def:level-subgroups} \\
\(K_n,\ O_n,\ K_m^{(0)},\ O_m^{(0)}\) & Definition~\ref{def:level-subgroups} \\
\(\mu,\ \mu_0\) & Definition~\ref{def:boundary-measure} \\
\(O,\ O^{(0)}\) & Remark~\ref{rem:measure-stabilizer} \\
\(p_J\) & Definition~\ref{def:haar-projection} \\
\(\lambda_G,\ C_\lambda^*(G)\) & Opening of Section~\ref{sec:compression} \\
\(P_C\) & Lemma~\ref{lem:path} \\
\(e_n\) & \hyperlink{notation-en}{Paragraph following equation~(\ref*{eq:plancherel-identity})} \\
\end{tabular}
\end{minipage}

\par\addvspace{\baselineskip}
\noindent\begin{minipage}{\linewidth}
\notationhead{Tree terminology}
\small\renewcommand{\arraystretch}{1.14}
\begin{tabular}{@{}p{.30\linewidth}@{\hspace{.025\linewidth}}p{.67\linewidth}@{}}
\textbf{Term} & \textbf{Where defined} \\ \hline
Depth, parent & Definition~\ref{def:tree-boundary} \\
Prefix, suffix, cylinder & Definitions~\ref{def:tree-boundary} and~\ref{def:leaf-pairs} \\
Child, sibling, descendant & Definitions~\ref{def:tree-boundary} and~\ref{def:side-branches} \\
Leaf, elementary refinement & Definitions~\ref{def:leaves} and~\ref{def:colorings} \\
Leaf pair & Definition~\ref{def:leaf-pairs} \\
Suffix-preserving lift & Definition~\ref{def:level-subgroups} (\(s_\sigma\)) \\
Terminal ball, side branches & Definition~\ref{def:side-branches} \\
\end{tabular}
\end{minipage}
\par

\Needspace{24\baselineskip}
\medskip
\begingroup
\setlength{\fboxsep}{8pt}%
\noindent\fbox{\begin{minipage}{\dimexpr\linewidth-2\fboxsep-2\fboxrule\relax}
\small
\textbf{Proof strategy for Theorem~\ref{thm:simplicity}.}
Suppose \(0\ne I\lhd C_\lambda^*(G)\) is a proper closed ideal.
Let \(\pi=\sigma\circ Q\), where \(Q\) is the quotient map and
\(\sigma:C_\lambda^*(G)/I\to\mathcal B(\mathcal H)\) is faithful and
nondegenerate. The associated unitary representation of \(G\) is weakly
contained in \(\lambda_G\). The subgroup \(P_C\) is defined in Lemma 4.3.

\medskip
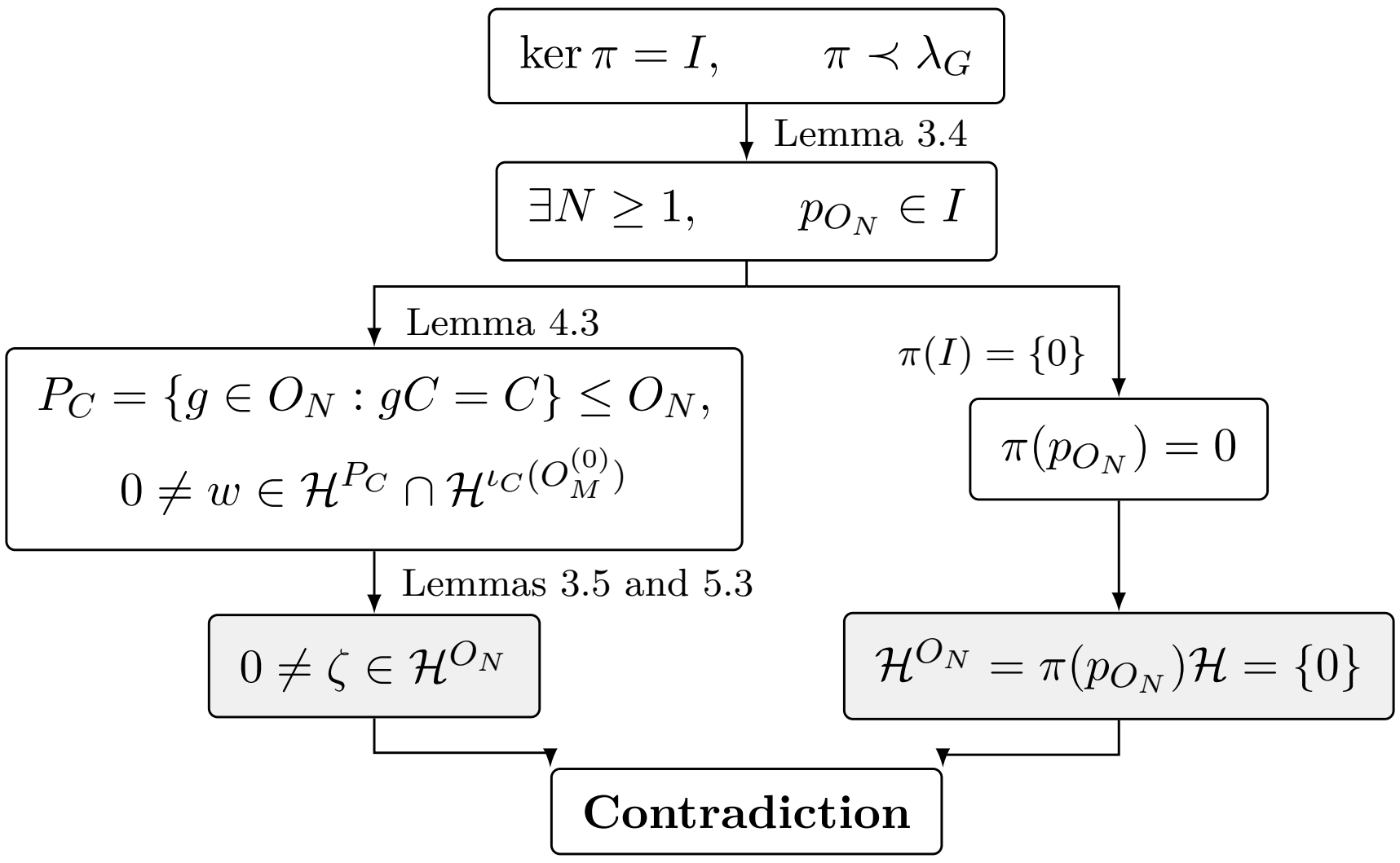
\centering
\begin{tikzpicture}[x=1cm,y=1cm,>=latex,line width=.55pt,font=\normalsize,
  stepbox/.style={draw,rounded corners=2pt,align=center,inner xsep=7pt,inner ysep=6pt},
  atarrow/.style={font=\footnotesize,fill=white,inner sep=2pt},
  conclusion/.style={stepbox,fill=black!6}]
  \node[stepbox] (start) at (0,0)
    {\(\ker\pi=I,\qquad \pi\prec\lambda_G\)};
  \node[stepbox] (level) at (0,-1.26)
    {\(\exists N\geq1,\qquad p_{O_N}\in I\)};
  \node[stepbox] (path-vector) at (-3.02,-3.19)
    {\(\begin{gathered}
       P_C=\{g\in O_N:gC=C\}\leq O_N,\\
       0\ne w\in\mathcal H^{P_C}\cap
                         \mathcal H^{\iota_C(O_M^{(0)})}
      \end{gathered}\)};
  \node[stepbox] (vanishing-projection) at (3.02,-3.19)
    {\(\pi(p_{O_N})=0\)};
  \node[conclusion] (nonzero) at (-3.02,-4.95)
    {\(0\ne \zeta\in \mathcal H^{O_N}\)};
  \node[conclusion] (zero) at (3.02,-4.95)
    {\(\mathcal H^{O_N}=\pi(p_{O_N})\mathcal H=\{0\}\)};
  \node[stepbox] (contradiction) at (0,-6.13) {\textbf{Contradiction}};
  \draw[->] (start.south) -- node[atarrow,right=4pt]{Lemma~\ref{lem:compression}} (level.north);
  \coordinate (fork) at (0,-1.87);
  \draw (level.south) -- (fork);
  \draw[->] (fork) -| node[atarrow,pos=.79,right=5pt]{Lemma~\ref{lem:path}} (path-vector.north);
  \draw[->] (fork) -| node[atarrow,pos=.81,left=5pt]{\(\pi(I)=\{0\}\)} (vanishing-projection.north);
  \draw[->] (path-vector.south) --
    node[atarrow,right=4pt]{Lemmas~\ref{lem:units} and~\ref{lem:orbitaverage}} (nonzero.north);
  \draw[->] (vanishing-projection.south) -- (zero.north);
  \draw[->] (nonzero.south) -- ++(0,-.28) -| (contradiction.north west);
  \draw[->] (zero.south) -- ++(0,-.28) -| (contradiction.north east);
\end{tikzpicture}
\end{minipage}}%
\endgroup
\par\medskip

\Needspace{7\baselineskip}
\section{Haar compression and local matrix units}\label{sec:compression}

We prove Lemma~\ref{lem:compression}, the first key step in the proof of
Theorem~\ref{thm:simplicity}: every nonzero closed two-sided ideal contains
an averaging projection \(p_{O_N}\).

From this section onward, we use the identifications
\[
 G=N_{d,k},\qquad G^{(0)}=N_{d,d},
\]
where \(G^{(0)}\) is the one-ball group from Definition~\ref{def:leaf-pairs}.
We write \(\lambda_G\) for the left regular representation of \(G\), so that
\[
 C_\lambda^*(G)=\overline{\lambda_G(C_c(G))}^{\|\cdot\|}.
\]

\begin{definition}[Weak equivalence]\label{def:weak-equivalence}
Two representations are \emph{weakly equivalent} if each is weakly
contained in the other \cite[Definition~F.1.1]{BHV}.
\end{definition}
\begin{definition}[Relative amenability]
A closed subgroup \(H\leq G\) is
\emph{relatively amenable in \(G\)} if every continuous affine action
of \(G\) on a nonempty compact convex subset of a locally convex
Hausdorff topological vector space has an \(H\)-fixed point
\cite[\S1]{CapraceMonod}.
\end{definition}

\begin{lemma}[Caprace, Le Boudec and Matte Bon {\cite[Corollary~4.5]{CLBM}}]\label{lem:quasireg}
Let \(H\) be a closed relatively amenable subgroup of \(G\). The quasi-regular
representation
\(\lambda_{G/H}\) is weakly equivalent to \(\lambda_G\).
\end{lemma}

The open subgroup \(O=\bigcup_n O_n\) is amenable as an increasing union
of compact groups, hence relatively amenable in \(G\). Since \(G/O\)
is discrete, its quasi-regular representation is
\(\rho(g)\delta_{xO}=\delta_{gxO}\) on \(\ell^2(G/O)\).
Lemma~\ref{lem:quasireg} with \(H=O\) gives
\(\|\rho(f)\|=\|\lambda_G(f)\|\) for every \(f\in C_c(G)\).
Thus \(\rho\) extends to a faithful representation of \(C_\lambda^*(G)\).

Put $\theta(x)=\langle\delta_O,\rho(x)\delta_O\rangle$ for $x\in C_\lambda^*(G)$,
with inner products linear in the second variable.

\begin{lemma}[Compression by averaging projections]\label{lem:compression}
For every $x\in C_\lambda^*(G)$ one has
\[
             \lim_{n\to\infty}\|p_{O_n}xp_{O_n}-\theta(x)p_{O_n}\|=0 .
\]
Every nonzero closed two-sided ideal of $C_\lambda^*(G)$ contains some $p_{O_N}$.
\end{lemma}
\begin{proof}
We first prove the following pointwise estimate for the group unitaries:
\[
 \bigl\|p_{O_n}\lambda_G(g)p_{O_n}-1_O(g)p_{O_n}\bigr\|\longrightarrow0
 \qquad(g\in G).
\]
If \(g\in O\), then \(g\in O_n\) for all sufficiently large \(n\).
Since \(p_{O_n}\) projects onto the \(O_n\)-fixed subspace,
\(\lambda_G(g)p_{O_n}=p_{O_n}\), which gives the estimate in this case.
For the rest of the pointwise argument fix \(g\notin O\) and put
\(\nu=g_*\mu\).

Choose a presentation of \(g\) with source leaves \([u_i]\) and image
leaves \([v_i]\), \(1\leq i\leq m\). On the \(i\)th leaf we have
\(g(u_i z)=v_i\alpha_i(z)\) for \(z\in Z\) and some \(\alpha_i\in U\).
For a finite suffix \(w\in W_d\), the inverse image of \([v_iw]\) is
\([u_i\alpha_i^{-1}(w)]\). The word \(\alpha_i^{-1}(w)\) has length
\(|w|\), so the cylinder measure formula gives
\[
 \mu([v_iw])=\frac{1}{k d^{|v_i|+|w|-1}},\qquad
 \nu([v_iw])=\mu([u_i\alpha_i^{-1}(w)])
            =\frac{1}{k d^{|u_i|+|w|-1}}.
\]
Thus \(\nu([v_iw])=c_i\mu([v_iw])\) with \(c_i=d^{|v_i|-|u_i|}\).
These subcylinders generate the Borel sets of \([v_i]\) and are closed
under nonempty intersections. Uniqueness of finite measures therefore
gives \(\nu|_{[v_i]}=c_i\mu|_{[v_i]}\).

Reorder the leaves so that \(c_+=c_1\) and \(c_-=c_m\) are, respectively, the largest and smallest values of the density of \(\nu\) with respect to \(\mu\).
Since \(g\notin O\), we have \(\nu\ne\mu\).
If all densities were equal, their common value would be \(1\), since
both measures are probabilities. Hence
\[
                r=\frac{c_+}{c_-}=d^s>1
                \qquad\text{for some integer }s\geq1.
\]
Fix \(\ell\geq1\). Choose one depth \(L\) so large that both
\(d^{L-|v_1|}\) and \(d^{L-|v_m|}\) are at least \(\ell\).
At depth \(L\) choose distinct balls \(C_1,\ldots,C_\ell\) inside
\([v_1]\) and distinct balls \(D_1,\ldots,D_\ell\) inside \([v_m]\).
All \(2\ell\) balls have the same \(\mu\)-measure.

For \(1\leq j\leq\ell\), let \(C_{j,1},\ldots,C_{j,r}\) be all the
descendants of \(C_j\) at distance \(s\) and put \(Y_j=C_j\sqcup D_j\).
Using suffix-preserving prefix replacements, let \(h_j\) interchange \(C_j\) and \(D_j\),
and let \(b_j\) send \(D_j\) to \(C_{j,1}\), \(C_{j,a}\) to \(C_{j,a+1}\) for \(1\le a<r\),
and \(C_{j,r}\) back to \(D_j\). Both are the identity outside \(Y_j\):

\[
 h_j=(C_j\ D_j),\qquad
 b_j=(D_j\ C_{j,1}\ \cdots\ C_{j,r}).
\]
The transposition \(h_j\) preserves \(\mu\). For every \(1\leq a\leq r\),
\[
 \nu(C_{j,a})=c_+\frac{\mu(C_j)}r
             =c_-\mu(D_j)=\nu(D_j).
\]
On each ball in this cycle the conditional suffix measure is uniform,
because the density is constant there. Thus \(b_j\) preserves \(\nu\)
on every Borel set. Since \(\nu=g_*\mu\), its stabilizer is \(gOg^{-1}\).
We have proved
\[
             H_j:=\langle h_j\rangle\leq O,\qquad
             J_j:=\langle b_j\rangle\leq gOg^{-1}.
\]

For \(x\in G\) abbreviate \(\mu_x=x_*\mu\) and define
\[
     f_j:G\longrightarrow[0,1],\qquad f_j(x)=\frac{\mu_x(C_j)}{\mu_x(Y_j)}.
\]
The denominator is positive since \(\mu\) has full support. For
\(t\in O\), \(\mu_{xt}=\mu_x\), so \(f_j\) is constant on each open
coset \(xO\). To compute the uniform averages of \(f_j\) over the \(H_j\) and \(J_j\)orbits of \(x\), note that both cycles preserve
\(Y_j\) and \(\mu_{tx}(C_j)=\mu_x(t^{-1}C_j)\). For the transposition \(h_j\),
\[
 \frac{f_j(x)+f_j(h_jx)}2
     =\frac{\mu_x(C_j)+\mu_x(D_j)}{2\mu_x(Y_j)}=\frac12 .
\]
For the cycle \(b_j\), \(C_j=Y_j\setminus D_j\), and the balls
\(b_j^{-a}D_j\), \(0\leq a\leq r\), partition \(Y_j\). Consequently
\[
 \frac1{r+1}\sum_{a=0}^r f_j(b_j^a x)
 =\frac1{r+1}\sum_{a=0}^r
       \left(1-\frac{\mu_x(b_j^{-a}D_j)}{\mu_x(Y_j)}\right)
 =\frac r{r+1}.
\]

Let \(M=M_{f_j}\) be multiplication by \(f_j\) on \(L^2(G)\), so
\(0\leq M\leq1\). If \(F=H_j\) or \(J_j\) and \(\zeta\) is an
\(F\)-fixed unit vector, left invariance of Haar measure gives, for \(t\in F\),
\[
 \langle\zeta,M\zeta\rangle
 =\int_G|\zeta(tx)|^2 f_j(tx)\,dx
 =\int_G|\zeta(x)|^2 f_j(tx)\,dx .
\]
The second equality uses \(\lambda_G(t^{-1})\zeta=\zeta\). For unit vectors \(\xi\in L^2(G)^{H_j}\) and \(\eta\in L^2(G)^{J_j}\), averaging over \(t\in H_j\) and \(t\in J_j\), respectively, and using the two formulas above gives
\[
       \langle\xi,M\xi\rangle=\frac12,\qquad
       \langle\eta,M\eta\rangle=\frac r{r+1}.
\]
Split \(1=M+(1-M)\). Cauchy--Schwarz applied to the two terms yields
\begin{align*}
 |\langle\xi,\eta\rangle|
 &\leq \|M^{1/2}\xi\|\|M^{1/2}\eta\|
       +\|(1-M)^{1/2}\xi\|\|(1-M)^{1/2}\eta\|\\
 &\leq \sqrt{\tfrac12\,\tfrac r{r+1}}
       +\sqrt{\tfrac12\,\tfrac1{r+1}}
   =\frac{\sqrt r+1}{\sqrt{2(r+1)}}=:\kappa<1 .
\end{align*}
The strict inequality follows from \(r>1\). Taking the supremum over
unit vectors in the two fixed spaces gives
\(\|p_{H_j}p_{J_j}\|\leq\kappa\), with the same \(\kappa\) for every \(j\).

Each of \(H_j\) and \(J_j\) acts trivially outside \(Y_j\), and the sets \(Y_j\) are pairwise disjoint. Thus elements, and hence the corresponding averaging projections, commute across indices. Set \(H=\prod_{j=1}^{\ell}H_j\)
and \(J=\prod_{j=1}^{\ell}J_j\). Both groups are finite, so the increasing
exhaustions of \(O\) and \(gOg^{-1}\) give an \(N=N(g,\ell)\) such that
\(H\leq O_n\) and \(J\leq gO_n g^{-1}\) for all \(n\geq N\).
For such \(n\) put \(R_n=\lambda_G(g)p_{O_n}\lambda_G(g)^*\). The inclusions of
fixed spaces give \(p_{O_n}\leq p_H\), \(R_n\leq p_J\), and hence
\begin{align*}
 \|p_{O_n}\lambda_G(g)p_{O_n}\|
 &=\|p_{O_n}R_n\|=\|p_{O_n} p_Hp_J R_n\|\\
 &\leq\|p_Hp_J\|
 =\left\|\prod_{j=1}^{\ell}(p_{H_j}p_{J_j})\right\|
 \leq\kappa^\ell .
\end{align*}
Here we use the fact that averaging over a finite direct product is the product of the
averages over its factors. First take the upper limit in \(n\), with
\(\ell\) fixed, and then let \(\ell\to\infty\). This proves the desired
convergence for \(g\notin O\).

Put \(D_n(g)=\|p_{O_n}\lambda_G(g)p_{O_n}-1_O(g)p_{O_n}\|\).
This is constant on each open double coset \(O_n g O_n\), hence is
measurable. We have \(D_n(g)\leq2\) and \(D_n(g)\to0\) for every \(g\).
Since \(\rho(g)\delta_O=\delta_{gO}\), we have
\(\langle\delta_O,\rho(g)\delta_O\rangle=1_O(g)\), and therefore
\(\theta(\lambda_G(f))=\int_O f(g)\,dg\) for \(f\in C_c(G)\).
It follows by dominated convergence that
\[
 \|p_{O_n}\lambda_G(f)p_{O_n}-\theta(\lambda_G(f))p_{O_n}\|
 \leq\int_G |f(g)|D_n(g)\,dg \longrightarrow 0.
\]
The maps \(a\mapsto p_{O_n}a p_{O_n}-\theta(a)p_{O_n}\) have norms at most \(2\).
The density of \(\lambda_G(C_c(G))\) therefore extends this convergence
to every \(a\in C_\lambda^*(G)\).

Suppose that a closed two-sided ideal \(I\) contains none of the \(p_{O_n}\),
and write \(Q:C_\lambda^*(G)\to C_\lambda^*(G)/I\) for the quotient map. Each \(Q(p_{O_n})\) is a nonzero
projection of norm one. Thus for \(b\in I\) the compression formula gives
\[
 |\theta(b)|=\|Q(\theta(b)p_{O_n}-p_{O_n}bp_{O_n})\|
       \leq\|\theta(b)p_{O_n}-p_{O_n}bp_{O_n}\|\longrightarrow0 .
\]
Now fix \(z\in I\) and \(x\in G\). Since \(\lambda_G(x)\in M(C_\lambda^*(G))\),
we have \(z\lambda_G(x)\in I\). Hence
\(b=\lambda_G(x)^*z^*z\lambda_G(x)\in I\). Using the multiplier extension of
\(\rho\) and \(\rho(x)\delta_O=\delta_{xO}\), we obtain
\[
       0=\theta(b)=\|\rho(z)\rho(x)\delta_O\|^2
                   =\|\rho(z)\delta_{xO}\|^2 .
\]
As \(x\) ranges over \(G\), these vectors \(\delta_{xO}\) exhaust the
canonical basis of \(\ell^2(G/O)\). Thus \(\rho(z)=0\), and faithfulness
of \(\rho\) gives \(z=0\). We conclude that \(I=0\), as required.
\end{proof}

The next lemma constructs matrix units of arbitrary size in the one-ball
corner. Besides their use in the coloring argument, these matrix units
rule out nonzero finite-dimensional representations of the corner in
Corollary~\ref{lem:corner}, a fact used in Lemma~\ref{lem:trace-vanishing}.

\begin{lemma}[Local matrix units]\label{lem:units}
In the one-ball group $G^{(0)}$, put $p=p_U$ and $D=pC_\lambda^*(G^{(0)})p$.
For every $L\geq2$ there exist $M\geq1$ and $v_1,\ldots,v_L\in D$
such that
\[
                 v_a^*v_b=\delta_{ab}p_{O_M^{(0)}}\qquad(1\leq a,b\leq L).
\]
In particular, the elements $v_av_b^*$ form a nonzero system of matrix
units.
\end{lemma}
\begin{proof}
Let $\mu_0$ be the uniform measure on $Z$, $O^{(0)}$ its stabilizer,
$\rho_0$ the quasi-regular representation on $\ell^2(G^{(0)}/O^{(0)})$,
and $\delta=\delta_{O^{(0)}}$. For $1\leq a\leq L$ let $g_a$ exchange
$[1]$ and $[2\,1^a]$ by prefix replacement and fix their complement,
where $1^a$ is the word of $a$ consecutive ones. The essential
supremum of $d(g_a)_*\mu_0/d\mu_0$ is $d^a$. This value depends only
on the double coset $Ug_aO^{(0)}$, since $U$ and $O^{(0)}$ preserve
$\mu_0$. The orbits $E_a=Ug_aO^{(0)}/O^{(0)}$ are therefore disjoint.
Each $E_a$ is finite, being a compact orbit in a discrete space. Put
\[
                b_a=|E_a|^{1/2}\,p\lambda_{G^{(0)}}(g_a)p\in D .
\]
Fix \(a\) and write \(x=g_aO^{(0)}\), so \(E_a=Ux\).
Since \(U\subseteq O^{(0)}\), every \(u\in U\) fixes the identity coset.
It follows that \(\rho_0(p)\delta=\delta\), while
\(\rho_0(g_a)\delta=\delta_x\). To compute \(\rho_0(p)\delta_x\),
evaluate it at \(y\in G^{(0)}/O^{(0)}\):
\[
 (\rho_0(p)\delta_x)(y)
   =\int_U\delta_{ux}(y)\,dm_U(u)
   =m_U\bigl(\{u\in U:ux=y\}\bigr).
\]
For \(y\notin E_a\) this set is empty. For each \(y\in E_a\) choose
\(u_y\in U\) with \(u_yx=y\), and let \(H=\{h\in U:hx=x\}\).
Then \(ux=y\) if and only if \(u_y^{-1}u\in H\), or equivalently \(u\in u_yH\).
The left cosets \(u_yH\), for \(y\in E_a\), partition \(U\).
By left invariance of the Haar probability measure,
\[
   U=\bigsqcup_{y\in E_a}u_yH,\qquad
   1=\sum_{y\in E_a}m_U(u_yH)=|E_a|\,m_U(H).
\]
Thus \(\rho_0(p)\delta_x=|E_a|^{-1}1_{E_a}\), and hence
\begin{align*}
 \rho_0(b_a)\delta
   &=|E_a|^{1/2}\rho_0(p)\rho_0(g_a)\rho_0(p)\delta\\
   &=|E_a|^{1/2}\rho_0(p)\delta_x
     =\frac{1_{E_a}}{|E_a|^{1/2}} .
\end{align*}
These vectors have norm one and disjoint supports, so they are orthonormal.
By Lemma~\ref{lem:compression} applied to $G^{(0)}$
and the finite family $b_a^*b_b$, we may choose $M$ so that
\[
 \max_{a,b}\|p_{O_M^{(0)}}b_a^*b_bp_{O_M^{(0)}}-\delta_{ab}p_{O_M^{(0)}}\|<1/L.
\]
Here $p_{O_M^{(0)}}\leq p$,
since $U\subset O_M^{(0)}$. Form the row $W=(b_1p_{O_M^{(0)}},\ldots,b_Lp_{O_M^{(0)}})$ and
the diagonal projection $Q=\operatorname{diag}(p_{O_M^{(0)}},\ldots,p_{O_M^{(0)}})\in M_L(D)$. Then
$WQ=W$, and the elements $W^*W,Q\in M_L(D)$ satisfy
\[
     \|W^*W-Q\|\leq L\max_{a,b}\|p_{O_M^{(0)}}b_a^*b_bp_{O_M^{(0)}}-\delta_{ab}p_{O_M^{(0)}}\|<1.
\]
In the corner $QM_L(D)Q$, the positive element $W^*W$ is invertible.
Set $(v_1,\ldots,v_L)=W(W^*W)^{-1/2}$, with the inverse taken in that
corner. The new row has Gram matrix $Q$ and satisfies $v_a p_{O_M^{(0)}}=v_a$.
The asserted relations follow. 
\end{proof}

\section{Symmetrizing leaves along paths}\label{sec:paths}

The main result of this section is Lemma~\ref{lem:path}. In any nonzero
representation weakly contained in \(\lambda_G\), it produces a nonzero 
vector fixed by the path stabilizer of a suitable descendant 
and by a local subgroup on that descendant (both subgroups are defined in Lemma 4.3).

\begin{definition}[Terminal ball and family of side branches]\label{def:side-branches}
Let \(A=[u]\) be a ball in \(X\) or \(Z\). Write
\(\operatorname{Ch}([u])=\{[ui]:i\in\Sigma_d\}\) for its set of children.
For \(h\geq0\) and \(w\in\Sigma_d^h\), let \(F=[uw]\) be the descendant
of \(A\) at distance \(h\) determined by \(w\).
Its path from \(A\) consists of the balls
\[
 A^{(j)}=[u(w|_j)]\quad(0\leq j\leq h),
 \qquad A^{(0)}=A,\quad A^{(h)}=F ,
\]
where \(w|_j\) is the prefix of \(w\) of length \(j\).
We call \(F\) the \emph{terminal ball} of this path. At step \(j\), we define
the \emph{family of side branches} \(\mathcal Q_j\) and its \emph{side-branch group} \(J(\mathcal Q_j)\) to be
\[
 \mathcal Q_j=\operatorname{Ch}(A^{(j-1)})\setminus\{A^{(j)}\},
 \qquad J(\mathcal Q_j)=K_{\mathcal Q_j}\rtimes S_{\mathcal Q_j}
 \quad (1\leq j\leq h).
\]
Thus each \(Q\in\mathcal Q_j\) has the same parent \(A^{(j-1)}\) as \(A^{(j)}\).
\end{definition}

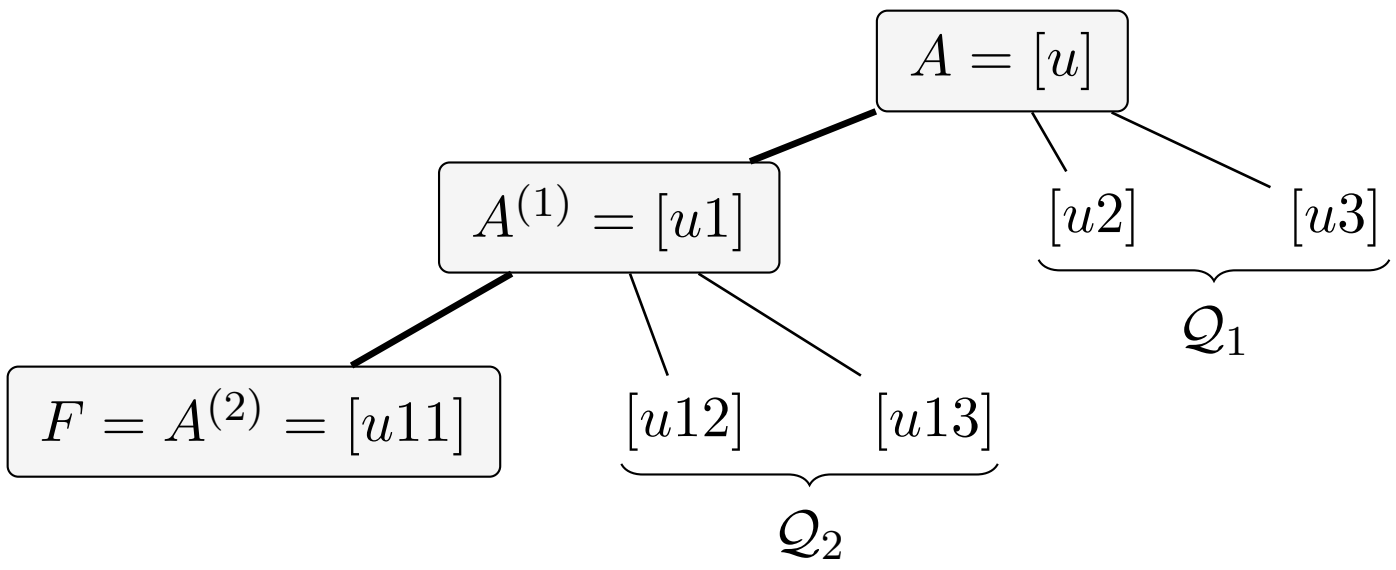
\begin{figure}[H]
\centering
\begin{tikzpicture}[
  x=1cm,y=0.9cm,
  pathball/.style={draw,rounded corners=2pt,fill=black!4,inner xsep=6pt,inner ysep=4pt},
  sibling/.style={inner sep=3pt},
  sideedge/.style={line width=.5pt},
  pathedge/.style={line width=1.25pt}]
  \node[pathball] (A) at (1.8,0) {\(A=[u]\)};
  \node[pathball] (B) at (-.8,-1.15) {\(A^{(1)}=[u1]\)};
  \node[sibling] (s12) at (2.4,-1.15) {\([u2]\)};
  \node[sibling] (s13) at (4,-1.15) {\([u3]\)};
  \node[pathball] (F) at (-3.15,-2.65) {\(F=A^{(2)}=[u11]\)};
  \node[sibling] (s22) at (-.3,-2.65) {\([u12]\)};
  \node[sibling] (s23) at (1.35,-2.65) {\([u13]\)};
  \draw[pathedge] (A) -- (B) (B) -- (F);
  \draw[sideedge] (A) -- (s12) (A) -- (s13)
                  (B) -- (s22) (B) -- (s23);
  \draw[decorate,decoration={brace,mirror,amplitude=4pt}]
    (2.04,-1.46) -- (4.36,-1.46) node[midway,below=5pt] {\(\mathcal Q_1\)};
  \draw[decorate,decoration={brace,mirror,amplitude=4pt}]
    (-.72,-2.96) -- (1.77,-2.96) node[midway,below=5pt] {\(\mathcal Q_2\)};
\end{tikzpicture}
\caption{Side branches for \(d=3\) and \(h=2\). The heavy edges follow
the path from \(A\) to \(F\). Each brace groups the two children left
behind at that step.}
\label{fig:side-branches}
\end{figure}

Removing the child on the path at each step gives the disjoint decomposition
\[
 A=F\ \sqcup\ \bigsqcup_{j=1}^{h}\ \bigsqcup_{Q\in\mathcal Q_j}Q .
\]
Figure~\ref{fig:side-branches} shows the two families for a path of length two.

For \(h=0\) we have \(F=A\) and the union of side branches is empty.

The next lemma starts with a vector fixed by the groups on the initial
balls and produces a nonzero vector fixed by the terminal-ball group at
suitable descendants and by the side-branch groups along the paths.

\begin{lemma}[Symmetrization along disjoint paths]\label{lem:symmetrize}
Let $\pi$ be a strongly continuous unitary representation of $G$ on
$\mathcal H$ with $\pi\prec\lambda_G$. Let $A_1,\ldots,A_t$, $t\geq1$,
be pairwise disjoint balls in $X$ and let $v\in\mathcal H$ be a unit vector fixed by every
$U_{A_i}$. Put $Y=\bigcup_{i=1}^t A_i$ and
$G_Y=\{g\in G:g|_{X\setminus Y}=\mathrm{id}\}$. There are descendants
$F_i\subseteq A_i$ and a nonzero vector in
$\mathcal H_v=\overline{\operatorname{span}}\{\pi(g)v:g\in G_Y\}$
fixed by $J(\{F_1,\ldots,F_t\})$ and by $J(\mathcal Q)$ for every
family $\mathcal Q$ of side branches on the paths from $A_i$ to $F_i$. The same
assertion holds for $G^{(0)}$ acting on $Z$.
\end{lemma}

\begin{proof}
We induct on $t$ in either boundary model. For $t=1$, take $F_1=A_1$
and retain $v$. Suppose $t\geq2$. The subgroup $G_Y$
is closed, being the intersection of the stabilizers of the points
outside $Y$. The restriction of $\pi$ to $G_Y$ on its invariant
subspace $\mathcal H_v$ is weakly contained in $\lambda_{G_Y}$
by the closed-subgroup argument in the proof of Lemma~\ref{lem:restriction}.
Lemma~\ref{lem:ucp} therefore gives a unital completely positive map
$\Phi:B(L^2(G_Y))\to B(\mathcal H_v)$ equivariant for conjugation.
Fix $y\in Y$. For each clopen $D\subseteq Y$, let $M_D$ be multiplication
on $L^2(G_Y)$ by $x\mapsto 1_D(xy)$, and set $E_D=\Phi(M_D)$.
The operators $E_D$ are positive and finitely additive on disjoint
clopen sets. Since $G_Y$ preserves $Y$ and
$\lambda_{G_Y}(g)M_D\lambda_{G_Y}(g)^*=M_{gD}$, we have
\[
 E_Y=1,\qquad \pi(g)E_D\pi(g)^*=E_{gD}\quad(g\in G_Y)
\]
on $\mathcal H_v$.

Set $\omega(D)=\langle v,E_Dv\rangle$. Choose
$B\in\{A_1,\ldots,A_t\}$ so that
\[
 \omega(B)=\max_{1\leq i\leq t}\omega(A_i).
\]
Then $\omega(B)\geq1/t$. Fix $s \in \mathbb{N}$ with $d^s>t(t-1)$.
In each of the other $t-1$ balls $A_i$, select one descendant
$C_i$ at distance $s$. Set
\[C:=\bigcup_{\substack{1\le i\le t\\ A_i\ne B}} C_i.\]
Since $U_{A_i}$
fixes $v$ and acts transitively on these $d^s$ descendants, covariance
and finite additivity give $\omega(C_i)=d^{-s}\omega(A_i)$.
Hence $\omega(B)>(t-1)\omega(C)$. Let
\[
 T=E_B-(t-1)E_C,\qquad R=1_{(0,\infty)}(T),\qquad z=Rv.
\]
The inequality $\langle v,Tv\rangle>0$ implies $z\ne0$.
Moreover, $\langle \xi,T\xi\rangle>0$ for each nonzero
$\xi\in R\mathcal H_v$, by the spectral theorem.

The subgroup $G_C$ preserves $B$ and $C$, so its action commutes
with $R$. The groups $U_B$, $U_{C_i}$, and $J(\mathcal Q)$ for each
side-branch family $\mathcal Q$ on the path from $A_i$ to $C_i$
also preserve $B$ and $C$ and fix $v$. Indeed, the balls in $\mathcal Q$ all have the same parent, so
their suffix-preserving permutations give
$S_{\mathcal Q}\leq U_{A_i}$. Also, $U_Q\leq U_{A_i}$ for every
$Q\in\mathcal Q$, since each $Q$ is contained in $A_i$. Hence
\[
 J(\mathcal Q)
 =\left(\prod_{Q\in\mathcal Q}U_Q\right)\rtimes S_{\mathcal Q}
 \leq U_{A_i}.
\]
All these groups therefore fix $z$. Every element $h$ of $U_B$
or of any such $J(\mathcal Q)$ has support disjoint from $C$
and hence commutes with $G_C$. Thus $\pi(h)\pi(g)z=\pi(g)\pi(h)z=\pi(g)z$
for every $g\in G_C$, so $\pi(h)$ fixes
$\overline{\operatorname{span}}\,\pi(G_C)z$ pointwise.

Apply the induction hypothesis in the original representation to the
$t-1$ balls $C_i$ and the unit vector $z/\|z\|$. It gives a family
$\mathcal F$ of $t-1$ terminal balls, with $F_i\subseteq C_i$ for
each $i$ with $A_i\ne B$, and a nonzero vector
$\eta\in\overline{\operatorname{span}}\,\pi(G_C)z\subseteq R\mathcal H_v$
fixed by $J(\mathcal F)$. Let $P$ be the average over
$S_{\mathcal F\cup\{B\}}$, and for $a\in\mathcal F$ let $s_a$ be the
suffix-preserving transposition of $a$ and $B$. The stabilizer of $B$
in $S_{\mathcal F\cup\{B\}}$ is $S_{\mathcal F}\subseteq J(\mathcal F)$,
which fixes $\eta$. Summing over its cosets gives
\[
 tP\eta=\eta+\sum_{a\in\mathcal F}\pi(s_a)\eta .
\]
Covariance gives
$\|E_B^{1/2}\pi(s_a)\eta\|=\|E_a^{1/2}\eta\|$. The balls $a \in \mathcal F$ are
disjoint subsets of $C$, so $\sum_{a\in\mathcal F}E_a\leq E_C$.
The triangle and Cauchy--Schwarz inequalities now give
\begin{align*}
 t\|E_B^{1/2}P\eta\|
 &\geq \|E_B^{1/2}\eta\|-\sum_{a\in\mathcal F}\|E_a^{1/2}\eta\|\\
 &\geq \sqrt{\langle\eta,E_B\eta\rangle}
       -\sqrt{(t-1)\langle\eta,E_C\eta\rangle}>0.
\end{align*}
Thus $P\eta\ne0$. Taking $B$ as its own terminal ball, we verify the
required invariance for each group.

\smallskip
\enlargethispage{\baselineskip}
\noindent\emph{(i) Permutations of the terminal balls.}
For every $r\in S_{\mathcal F\cup\{B\}}$, left multiplication by $r$
permutes the terms in the average defining $P\eta$. Hence
$\pi(r)P\eta=P\eta$.

\smallskip
\noindent\emph{(ii) Internal groups of the terminal balls.}
By induction, $\eta$ is fixed by $U_F$ for every $F\in\mathcal F$.
It is also fixed by $U_B$, since $U_B$ fixes
$\overline{\operatorname{span}}\,\pi(G_C)z$ pointwise. Thus $\eta$ is fixed by the product
$K_{\mathcal F\cup\{B\}}=\prod_{D\in\mathcal F\cup\{B\}}U_D$.
Fix $s\in S_{\mathcal F\cup\{B\}}$. For each terminal ball
$D\in\mathcal F\cup\{B\}$, the map $s^{-1}$ carries $D$ onto $s^{-1}D$
and preserves suffixes. Thus $s^{-1}U_Ds=U_{s^{-1}D}$. Since
$D\mapsto s^{-1}D$ is a permutation of $\mathcal F\cup\{B\}$, we have
\[
 s^{-1}K_{\mathcal F\cup\{B\}}s
 =\prod_{D\in\mathcal F\cup\{B\}}U_{s^{-1}D}
 =K_{\mathcal F\cup\{B\}}.
\]
In particular, $s^{-1}ks\in K_{\mathcal F\cup\{B\}}$ for every
$k\in K_{\mathcal F\cup\{B\}}$. Since $K_{\mathcal F\cup\{B\}}$ fixes
$\eta$, it follows that
\[
 \pi(k)\pi(s)\eta
 =\pi(s)\pi(s^{-1}ks)\eta
 =\pi(s)\eta .
\]
Averaging over $s$ gives $\pi(k)P\eta=P\eta$. Together with (i),
this shows that $J(\mathcal F\cup\{B\})$ fixes $P\eta$.

\smallskip
\enlargethispage{\baselineskip}
\noindent\emph{(iii) Side-branch groups.}
Fix $i$ with $A_i\ne B$, and let $F_i\in\mathcal F$ be the terminal
ball in $C_i$. The side-branch groups along the path from $A_i$ to
$C_i$ fix $\overline{\operatorname{span}}\,\pi(G_C)z$ pointwise,
as shown above, and hence fix $\eta$. Those along the path from $C_i$
to $F_i$ fix $\eta$ by induction. For each such side-branch family
$\mathcal Q$, its balls are disjoint from every terminal ball.
Thus each $h\in J(\mathcal Q)$ commutes with every
$s\in S_{\mathcal F\cup\{B\}}$, since their supports are disjoint.
It follows that
\[
 \pi(h)\pi(s)\eta=\pi(s)\pi(h)\eta=\pi(s)\eta .
\]
Averaging over $S_{\mathcal F\cup\{B\}}$ shows that $J(\mathcal Q)$ fixes $P\eta$.
The path from $B$ to itself has no side branches.

Finally, $S_{\mathcal F\cup\{B\}}\subseteq G_Y$ and $\mathcal H_v$
is $G_Y$-invariant, so $P\eta\in\mathcal H_v$. This completes the
induction.
\end{proof}

\begin{lemma}[A vector fixed by the path stabilizer]\label{lem:path}
Let $\pi\prec\lambda_G$ be a strongly continuous unitary representation
on a nonzero Hilbert space $\mathcal H$. Fix $N,M\geq1$ and a ball
$D=[u]\in \mathcal{D}_N$. For each descendant $C$ of $D$, define its
\emph{path stabilizer} by $P_C=\{g\in O_N:gC=C\}$.
For some $h\geq0$, the ball $C=[u1^h]$, where $1^h = 11 \dots 1$
is the string of $h$ ones, satisfies
\[
 \mathcal H^{P_C}\cap\mathcal H^{\iota_C(O_M^{(0)})}\ne0.
\]
\end{lemma}

\begin{proof}
For any $\xi\in\mathcal H$,
\[
 \|\pi(m_{K_\ell})\xi-\xi\|
 \leq\sup_{g\in K_\ell}\|\pi(g)\xi-\xi\|\longrightarrow0\quad(\ell\to\infty)
\]
by strong continuity and the neighborhood basis property of $K_\ell$.
Choose a nonzero $\xi$. For all sufficiently large $\ell$ its average
is nonzero, so we may take $\ell$ with
$s=|\mathcal{D}_\ell|\geq |\mathcal{D}_N|-1+d^M$ and $\mathcal H^{K_\ell}\ne0$.
Apply Lemma~\ref{lem:symmetrize} to a unit $K_\ell$-fixed vector and
all $s$ balls of $\mathcal{D}_\ell$. The terminal balls, forming a family
$\mathcal F$ of size $s$, together with all their side branches
partition $X$. The resulting nonzero vector $\eta$ is fixed by
$J(\mathcal F)$ and by the group of each side-branch family.

Reserve two disjoint subfamilies of $\mathcal F$ of sizes $|\mathcal{D}_N|-1$
and $d^M$. Since $s\equiv |\mathcal{D}_N|\equiv k\pmod{d-1}$ and
$d^M\equiv1\pmod{d-1}$, the remaining terminal balls can be partitioned into subfamilies of size $d-1$. Let $h$ be the total number of these subfamilies and the original side-branch families, and list them as $\mathcal Q_1,\ldots,\mathcal Q_h$. The vector $\eta$ is fixed by
the group $J$ of each listed or reserved family.

Set $C=[u1^h]$. Match the first reserved family to
$\mathcal B_0=\mathcal{D}_N\setminus\{D\}$ and the second to the family
$\mathcal B_*=\{[u1^h w]:\ w\in\{1,\ldots,d\}^M\}$. Match
$\mathcal Q_i$ to
\[
 \mathcal B_i=\{[u1^{i-1}j]:2\leq j\leq d\}
 \qquad (1\leq i\leq h).
\]
The balls in the families $\mathcal B_0,\dots,\mathcal B_h$, and $\mathcal B_*$ partition $X$, as illustrated in Figure~\ref{fig:path-target}.

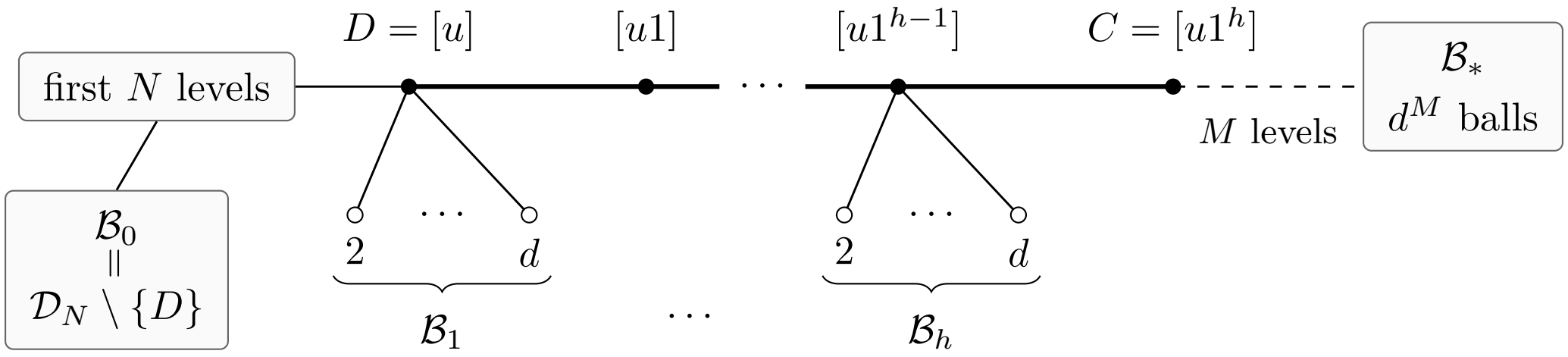
\begin{figure}[H]
\centering
\begin{tikzpicture}[x=1cm,y=1cm,font=\small,
  family/.style={draw=black!60,rounded corners=2pt,inner xsep=6pt,
    inner ysep=5pt,align=center,fill=black!2},
  pathline/.style={line width=1.15pt},
  branch/.style={line width=.55pt}]
  \node[family] (top) at (-.15,0) {first \(N\) levels};
  \node[family] (outside) at (-.50,-1.60)
       {\(\mathcal B_0\)\\[-2pt]\rotatebox{90}{\(=\)}\\[-2pt]\(\mathcal{D}_N\setminus\{D\}\)};
  \draw[branch] (top.south)--(outside.north) (top.east)--(2.05,0);

  \draw[pathline] (2.05,0)--(4.12,0)--(4.76,0)
                  (5.51,0)--(6.32,0)--(8.72,0);
  \node at (5.135,0) {\(\cdots\)};
  \foreach \x/\lab in {2.05/{D=[u]},4.12/{[u1]},6.32/{[u1^{h-1}]},8.72/{C=[u1^h]}}{
    \fill (\x,0) circle (2pt);
    \node[above=5pt] at (\x,0) {\(\lab\)};
  }

  \foreach \x/\i in {2.05/1,6.32/h}{
    \foreach \offset/\j in {-.47/2,1.05/d}{
      \draw[branch] (\x,0)--(\x+\offset,-1.12);
      \filldraw[draw=black,fill=white] (\x+\offset,-1.12) circle (1.9pt);
      \node[below=2pt] at (\x+\offset,-1.12) {\(\j\)};
    }
    \node at (\x+.29,-1.12) {\(\cdots\)};
    \draw[decorate,decoration={brace,mirror,amplitude=4pt}]
      (\x-.66,-1.65)--(\x+1.24,-1.65)
      node[midway,below=6pt] {\(\mathcal B_{\i}\)};
  }
  \node at (4.5,-2.01) {\(\cdots\)};

  \node[family] (terminal) at (11.25,0)
       {\(\mathcal B_*\)\\[3pt]\(d^M\) balls};
  \draw[branch,dashed] (8.72,0)--(terminal.west)
    node[midway,below=4pt,align=center,font=\footnotesize] {\(M\) levels};
\end{tikzpicture}
\caption{The leaves at level \(N\) are \(D\) and the balls in \(\mathcal B_0\).
Along the heavy path, child \(1\) continues toward \(C\).
At step \(i\), children \(2,\ldots,d\) form \(\mathcal B_i\)
(a single child when \(d=2\)). The family \(\mathcal B_*\) consists of
all balls exactly \(M\) levels below \(C\).
For \(h=1\) there is one side family. For \(h=0\) there are none and \(C=D\).}
\label{fig:path-target}
\end{figure}

Choose a bijection on each pair
of corresponding families. Extending by suffix-preserving maps gives
$g\in G$ that conjugates each source group $J$ onto its target group.
Hence $w=\pi(g)\eta\ne0$ is fixed by $J(\mathcal B_0)$,
$J(\mathcal B_*)$ and each $J(\mathcal B_i)$.

Write $D_i=[u1^i]$ for $0\leq i\leq h$, so $D_0=D$ and $D_h=C$.
An element of $P_C$ preserves $D$ setwise, since $D$ is the unique
level-$N$ ball containing $C$. On the other level-$N$ balls it may act
by any element of $J(\mathcal B_0)$. Inside $D$ it acts by a rooted
automorphism. At $D_{i-1}$, for $1\leq i\leq h$, it must preserve
the child $D_i$ because it contains $C$. It may permute the other children
arbitrarily and choose a rooted isomorphism on each of their subtrees.
These choices give exactly $J(\mathcal B_i)$. On $C$, any element of $U_C$ can act. Conversely, these actions have disjoint supports
and any choice of them gives an element of $O_N$ preserving $C$. Hence
\[
 P_C=J(\mathcal B_0)\times \left( \prod_{i=1}^h J(\mathcal B_i) \right)\times U_C,
\]
with the middle product empty when $h=0$. In suffix coordinates on $C$,
$\mathcal B_*$ consists of all depth-$M$ balls, so
$\iota_C(O_M^{(0)})=J(\mathcal B_*)\supseteq U_C$.
Since $w$ is fixed by $J(\mathcal B_*)$ and by every $J(\mathcal B_i)$
for $0\leq i\leq h$, it is fixed by both $P_C$ and $\iota_C(O_M^{(0)})$.
\end{proof}

\section{Leaf colorings and simplicity}\label{sec:color}

Our goal is to obtain a nonzero \(O_N\)-fixed vector from the one
constructed in Lemma~\ref{lem:path}. To this end, we introduce a coloring
of the leaves of a finite rooted tree.

\enlargethispage{\baselineskip}
\begin{definition}[Leaf colorings and stabilizers]\label{def:colorings}
A \emph{leaf} of a finite rooted tree is a vertex with no children.
Thus the leaves are the endpoints of the maximal paths directed away
from the root. Let \(V\) be the set of leaves,
let \(\Gamma\) be the rooted automorphism group of the tree, and fix
\(L\geq1\). A \emph{leaf coloring} is a map
\(b:V\to\{0,\ldots,L\}\). 
For \(g\in\Gamma\) and \(B\in V\), write \((gb)(B)=b(g^{-1}B)\). The stabilizer of \(b\) and the pointwise
stabilizer of a set \(S\subseteq V\) are, respectively,
\begin{align*}
 \operatorname{Stab}_\Gamma(b)&=\{g\in\Gamma:gb=b\},\\
 \operatorname{Fix}_\Gamma(S)&=\{g\in\Gamma:gB=B\text{ for every }B\in S\}.
\end{align*}
\end{definition}

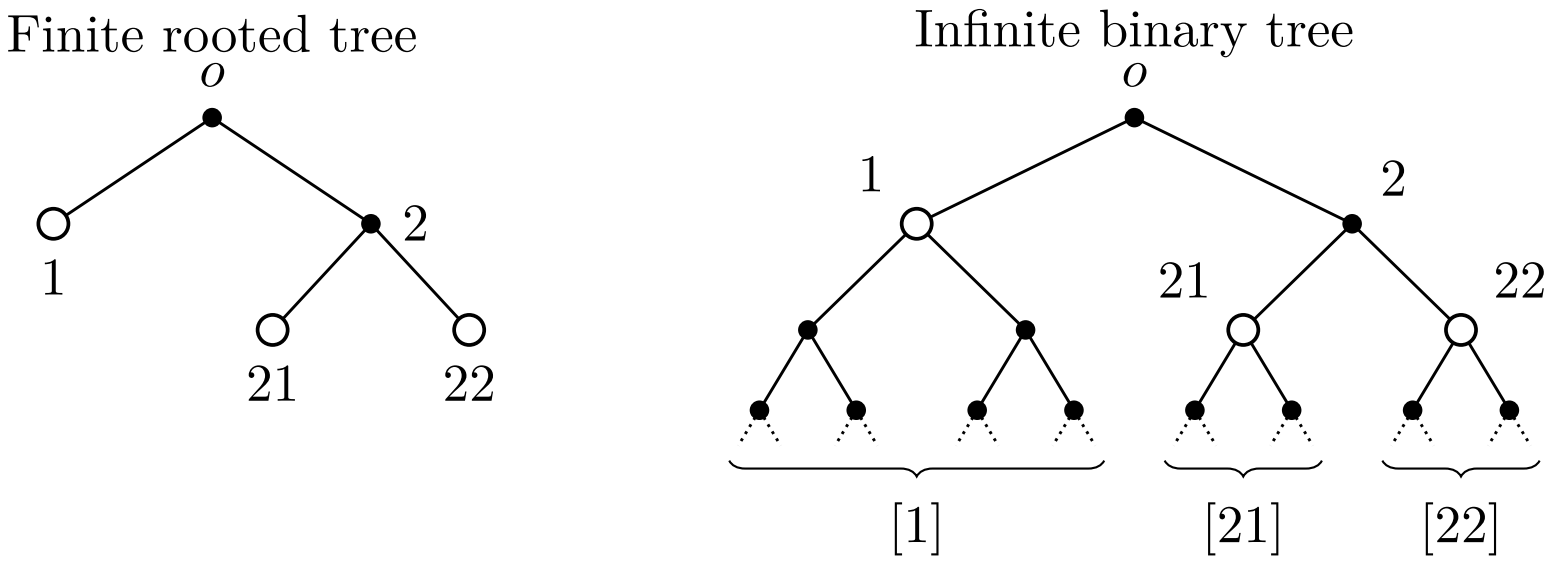
\begin{figure}[H]
\centering
\begin{tikzpicture}[
  x=1cm,y=0.9cm,font=\small,
  vertex/.style={circle,fill=black,inner sep=1.3pt},
  cut/.style={circle,draw,fill=white,inner sep=2.0pt,line width=.7pt},
  branch/.style={line width=.55pt},
  continuation/.style={densely dotted,line width=.55pt}]
\begin{scope}
  \node at (0,.62) {Finite rooted tree};
  \coordinate (root) at (0,0);
  \coordinate (one) at (-1.05,-.78);
  \coordinate (two) at (1.05,-.78);
  \coordinate (twoone) at (.4,-1.56);
  \coordinate (twotwo) at (1.7,-1.56);
  \draw[branch] (one)--(root)--(two) (twoone)--(two)--(twotwo);
  \node[vertex,label=above:$o$] at (root) {};
  \node[cut,label=below:$1$] at (one) {};
  \node[vertex,label=right:$2$] at (two) {};
  \node[cut,label=below:$21$] at (twoone) {};
  \node[cut,label=below:$22$] at (twotwo) {};
\end{scope}
\begin{scope}[xshift=6.1cm]
  \node at (0,.62) {Infinite binary tree};
  \coordinate (r) at (0,0);
  \coordinate (a) at (-1.44,-.78);
  \coordinate (b) at (1.44,-.78);
  \coordinate (aa) at (-2.16,-1.56);
  \coordinate (ab) at (-.72,-1.56);
  \coordinate (ba) at (.72,-1.56);
  \coordinate (bb) at (2.16,-1.56);
  \draw[branch] (a)--(r)--(b) (aa)--(a)--(ab) (ba)--(b)--(bb);
  \foreach \parent in {aa,ab,ba,bb}{
    \foreach \offset in {-.32,.32}{
      \draw[branch] (\parent)--++(\offset,-.59) coordinate (child);
      \node[vertex] at (child) {};
      \draw[continuation] (child) -- ++(-.14,-.26)
                           (child) -- ++(.14,-.26);
    }
  }
  \node[vertex,label=above:$o$] at (r) {};
  \node[cut,label=above left:$1$] at (a) {};
  \node[vertex,label=above right:$2$] at (b) {};
  \node[vertex] at (aa) {}; \node[vertex] at (ab) {};
  \node[cut,label=above left:$21$] at (ba) {};
  \node[cut,label=above right:$22$] at (bb) {};
  \foreach \lo/\hi/\word in {-2.68/-.20/1,.20/1.24/21,1.64/2.68/22}{
    \draw[decorate,decoration={brace,mirror,amplitude=3pt}]
      (\lo,-2.52) -- (\hi,-2.52)
      node[midway,below=4pt] {$[\word]$};
  }
\end{scope}
\end{tikzpicture}
\caption{The three circled vertices \(1,21,22\) are the leaves of the
finite tree. On the right, branching continues indefinitely below each
of them. The corresponding boundary balls give
\(Z=[1]\sqcup[21]\sqcup[22]\).}
\label{fig:leaf-cylinders}
\end{figure}

\Needspace{7\baselineskip}
\begin{unnumremark}
Each leaf partition \(\mathcal P\) of \(X\) or \(Z\) in
Definition~\ref{def:leaves} determines a finite rooted tree.
Take the words labeling its balls and all their prefixes.
A vertex \(u\) is a leaf of this tree exactly when \([u]\in\mathcal P\).
In the ambient infinite tree, \([u]\) is the set of all rays passing
through \(u\). Every ray passes through exactly one such vertex,
so \(u\mapsto[u]\) identifies the leaves of the finite tree with
the balls of \(\mathcal P\). We use the term \emph{leaf} for either
a leaf of this finite tree or its corresponding boundary ball, as the
context dictates. Figure~\ref{fig:leaf-cylinders} shows the correspondence
on the binary boundary \(Z=\{1,2\}^{\mathbb N}\).
\end{unnumremark}

\begin{lemma}[Distinguishing a set of leaves]
\label{lem:color}
Let $m\geq 1$ be an integer and put $L=m+1$. Let $T$ be a finite rooted tree in which
each vertex has at most $m$ children, and let $V$ be its set of leaves.
Let $\Gamma$ be the group of rooted automorphisms of $T$.
For every nonempty subset $S\subseteq V$, there exists a coloring
$b\colon V\to\{0,1,\ldots,L\}$ such that
\[
  b^{-1}(0)=V\setminus S
  \quad\text{and}\quad
  \operatorname{Stab}_{\Gamma}(b)=\operatorname{Fix}_{\Gamma}(S).
\]
\end{lemma}

\begin{proof}
Let $T_S$ be the subtree of $T$ formed by the union of the paths
from the root to the leaves in $S$.
Give the root color $1$ and every vertex outside $T_S$ color $0$.
Read the colors $1,\ldots,L$ cyclically, so that $1$ follows $L$.
Starting at the root, proceed down the tree as follows.
If a vertex of color $a$ has $t\geq 1$ children in $T_S$,
assign them the $t$ consecutive colors $a,a+1,\ldots,a+t-1$
in any order, using each color once (see Figure~\ref{fig:leaf-coloring}).
Let $b$ be the restriction of this coloring to $V$.
The leaves of $T$ that lie in $T_S$ are precisely those in $S$,
so $b^{-1}(0)=V\setminus S$.

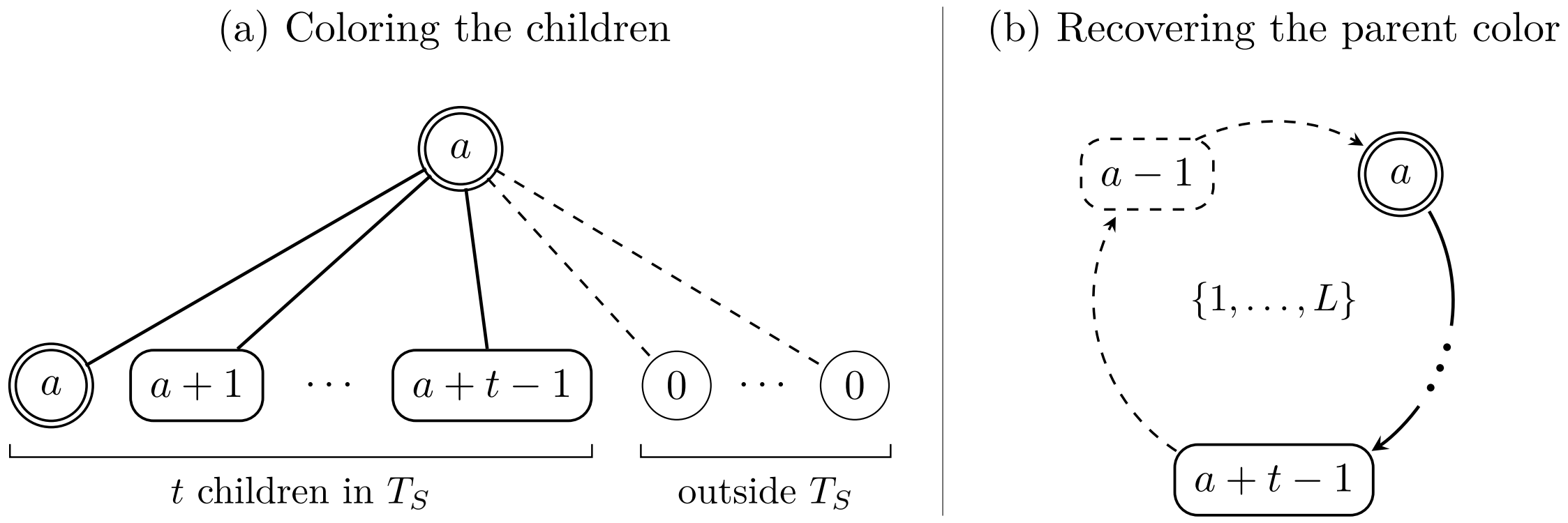
\begin{figure}[htbp]
\centering
\resizebox{.99\linewidth}{!}{%
\begin{tikzpicture}[
  font=\normalsize,
  lc edge/.style={draw=black,line width=.85pt},
  lc off/.style={draw=black,dashed,line width=.65pt},
  lc color/.style={draw=black,fill=white,
    rounded corners=6pt,line width=.7pt,inner xsep=5pt,
    minimum width=.73cm,minimum height=.65cm},
  lc first/.style={circle,draw=black,fill=white,
    double=white,double distance=1pt,line width=.65pt,
    minimum size=.71cm,inner sep=0pt},
  lc zero/.style={circle,draw=black,text=black,fill=white,
    minimum size=.63cm,inner sep=0pt},
  lc arrow/.style={->,>=stealth},
  lc bracket/.style={draw=black,line width=.45pt}
]
\node at (3.90,3.75) {(a) Coloring the children};
\node[lc first] (parent) at (4.05,2.66) {$a$};
\node[lc first] (first) at (.28,.48) {$a$};
\node[lc color] (second) at (1.62,.48) {$a+1$};
\node (more) at (2.87,.48) {$\cdots$};
\node[lc color] (last) at (4.34,.48) {$a+t-1$};
\node[lc zero] (z1) at (6.04,.48) {$0$};
\node at (6.86,.48) {$\cdots$};
\node[lc zero] (z2) at (7.68,.48) {$0$};
\foreach \v in {first,second,last}
  \draw[lc edge] (parent) -- (\v);
\foreach \v in {z1,z2}
  \draw[lc off] (parent) -- (\v);
\draw[lc bracket] (-.10,-.06) -- ++(0,-.12) -- (5.26,-.18) -- ++(0,.12);
\draw[lc bracket] (5.71,-.06) -- ++(0,-.12) -- (8.01,-.18) -- ++(0,.12);
\node[font=\small] at (2.58,-.51) {$t$ children in $T_S$};
\node[font=\small] at (6.86,-.51) {outside $T_S$};
\draw[black,very thin] (8.49,-.72) -- (8.49,3.97);

\node at (11.54,3.75) {(b) Recovering the parent color};
\begin{scope}[shift={(11.54,1.26)}]
  \def\rad{1.65}
  \node[lc first] at (45:\rad) {$a$};
  \node[lc color] at (-90:\rad) {$a+t-1$};
  \node[lc color,lc off,fill=white,text=black] at (135:\rad) {$a-1$};
  \draw[lc off,lc arrow] (116:\rad) arc (116:60:\rad);
  \draw[lc edge] (30:\rad) arc (30:-8:\rad);
  \foreach \ang in {-15,-22,-29}
    \fill[black] (\ang:\rad) circle (1pt);
  \draw[lc edge,lc arrow] (-36:\rad) arc (-36:-57:\rad);
  \draw[lc off,lc arrow] (-123:\rad) arc (-123:-208:\rad);
  \node[font=\small] at (0,0) {$\{1,\ldots,L\}$};
\end{scope}
\end{tikzpicture}%
}
\caption{Solid edges in (a) belong to $T_S$. In (b), the nonzero
child colors form a block starting at $a$. Since $t<L$, the
preceding color $a-1$ is missing from the block.}
\label{fig:leaf-coloring}
\end{figure}

The leaf colors determine all vertex colors by induction upwards.
If all children of an internal vertex have color $0$, then so does
the vertex itself. Otherwise, the nonzero colors of its children
form a consecutive block of length $1\leq t\leq m<L$ in the cyclic order.
The parent's color is the unique member of this block whose predecessor
lies outside it.

Thus every $g\in\operatorname{Stab}_{\Gamma}(b)$ preserves all vertex
colors. Since $g$ fixes the root and the children in $T_S$ of any
given vertex have distinct nonzero colors, induction on depth shows
that $g$ fixes $T_S$ pointwise. In particular, $g$ fixes $S$ pointwise.
Conversely, every $g\in\operatorname{Fix}_{\Gamma}(S)$ preserves $b$,
since it permutes $V\setminus S$, on which $b$ vanishes.
\end{proof}

The next lemma gives the second key step in the proof of
Theorem~\ref{thm:simplicity}: a leaf coloring makes it possible to average
orthogonal translates and obtain a nonzero fixed vector.

\begin{lemma}[Averaging orthogonal translates]\label{lem:orbitaverage}
Let \(V,m,L\) be as in Lemma~\ref{lem:color}. Let \(\Gamma\) be the
rooted automorphism group of the tree and \(u\colon\Gamma\to
\mathcal U(\mathcal K)\) a unitary representation on a Hilbert space \(\mathcal K\).
For each \(B\in V\), suppose that operators
\((e^B_{ab})_{1\leq a,b\leq L}\) on \(\mathcal K\) satisfy
\[
 (e^B_{ab})^*=e^B_{ba},\qquad
 e^B_{ab}e^B_{ij}=\delta_{bi}e^B_{aj},\qquad
 u_g e^B_{ab}u_g^*=e^{gB}_{ab}\quad(g\in\Gamma).
\]
Suppose also that the families at distinct leaves commute. If some
\(C\in V\) admits a vector \(0\ne w'\in \mathcal K\) such that
\(e^C_{11}w'=w'\) and \(u_gw'=w'\) whenever \(gC=C\), then
\(\mathcal K^\Gamma\ne\{0\}\).
\end{lemma}

\begin{proof}
For each \(B\in V\), set
\[
 p_j^B=e^B_{jj}\quad(1\leq j\leq L),\qquad
 p_0^B=1_{\mathcal K}-\sum_{j=1}^L p_j^B .
\]
These are mutually orthogonal projections with sum \(1_{\mathcal K}\).
For each map \(a\colon V\to\{0,\ldots,L\}\), put
\[
                         P_a=\prod_{B\in V}p^B_{a(B)} .
\]
The factors commute because they belong to distinct leaves. If \(a\ne a'\),
the two maps differ at some leaf, so \(P_aP_{a'}=0\). Moreover,
\[
       \sum_a P_a=\prod_{B\in V}\left(\sum_{j=0}^L p_j^B\right)
                  =1_{\mathcal K}.
\]
Since \(w'\ne0\), we can choose a coloring \(c\colon V\to\{0,\ldots,L\}\) with \(\xi=P_cw'\ne0\).
We have \(c(C)=1\), since \(p_1^Cw'=w'\).

Let \(S=\{B\in V:c(B)\ne0\}\), so \(C\in S\), and let
\[
                 J=\{g\in\Gamma:gB=B\text{ for every }B\in S\}.
\]
For the action of $\Gamma$ on leaf colorings defined above, covariance gives
\(u_gP_a u_g^*=P_{ga}\). Each \(g\in J\) fixes \(S\) pointwise and
permutes its complement, where \(c\) is equal to \(0\). Thus \(gc=c\).
Since \(gC=C\), the hypothesis gives \(u_gw'=w'\), and hence
\[
                     u_g\xi=P_{gc}u_gw'=P_cw'=\xi .
\]

Apply Lemma~\ref{lem:color} to \(S\). It gives a coloring
\(b\colon V\to\{0,\ldots,L\}\) that is nonzero precisely on \(S\)
and whose stabilizer in \(\Gamma\) is \(J\). To pass from \(c\) to \(b\), put
\[
             T=\prod_{B\in S}e^B_{b(B),c(B)},\qquad \eta=T\xi .
\]
Both indices are positive on \(S\). The matrix-unit relations at each leaf
and commutation across leaves give
\[
 T^*T=\prod_{B\in S}p^B_{c(B)},\qquad
 TT^*=\prod_{B\in S}p^B_{b(B)} .
\]
Since \(P_c\xi=\xi\), we have \(T^*T\xi=\xi\) and hence
\(\|\eta\|^2=\langle\xi,T^*T\xi\rangle=\|\xi\|^2>0\).
Also \(TT^*\eta=\eta\). For every \(B\notin S\), \(p_0^B\) commutes
with \(T\) and fixes \(\xi\), so it fixes \(\eta\) as well.
Together these identities give \(P_b\eta=\eta\).
Every \(g\in J\) fixes each \(B\in S\), so covariance gives
\(u_gTu_g^*=T\). Therefore \(u_g\eta=T u_g\xi=\eta\).

For every \(g\in\Gamma\) we now have
\(u_g\eta=P_{gb}u_g\eta\). If \(gJ\ne hJ\), then \(gb\ne hb\)
because the stabilizer of \(b\) is \(J\). Thus \(P_{gb}P_{hb}=0\),
and \(u_g\eta\) and \(u_h\eta\) are orthogonal. Since \(u_g\eta\)
depends only on \(gJ\), the group average satisfies
\begin{align*}
 \left\|\frac{1}{|\Gamma|}\sum_{g\in\Gamma}u_g\eta\right\|^2
  &=\left\|\frac{1}{[\Gamma:J]}\sum_{gJ\in\Gamma/J}u_g\eta\right\|^2\\
  &=\frac{1}{[\Gamma:J]^2}\sum_{gJ\in\Gamma/J}\|u_g\eta\|^2
    =\frac{\|\eta\|^2}{[\Gamma:J]}>0 .
\end{align*}
Left multiplication permutes the summands in the group average, so the
average is a nonzero vector in \(\mathcal K^\Gamma\).
\end{proof}

\begin{theorem}\label{thm:simplicity}
For all integers \(d,k\geq2\), the reduced group \(C^*\)-algebra
\(C_\lambda^*(N_{d,k})\) is simple.
\end{theorem}

\begin{proof}
Suppose that \(I\) is a nonzero proper closed two-sided ideal of \(C_\lambda^*(G)\). Compose the quotient map with a faithful
nondegenerate representation of \(C_\lambda^*(G)/I\) on a Hilbert space
\(\mathcal H\). Denote the associated strongly continuous unitary
representation of \(G\) and its integrated form by \(\pi\). Then
\(\pi\prec\lambda_G\). By Lemma~\ref{lem:compression}, there is
\(N\geq1\) with \(p_{O_N}\in I\), so
\begin{equation}\label{eq:vanish-fixed}
       \mathcal H^{O_N}=\pi(p_{O_N})\mathcal H=\{0\}.
\end{equation}

Set \(r=|\mathcal{D}_N|\), \(m=\max\{r,d\}\) and \(L=m+1\).
Apply Lemma~\ref{lem:units} to \(L\) and choose \(M\geq1\) and
\(v_1,\ldots,v_L\in pC_\lambda^*(G^{(0)})p\), where \(p=p_U\), with
\(v_a^*v_b=\delta_{ab}p_{O_M^{(0)}}\). Fix \(D\in \mathcal{D}_N\).
Lemma~\ref{lem:path}, applied to \(N,M,D\), gives a descendant \(C\)
of \(D\), at some distance \(h\geq0\), and a nonzero \(w\in\mathcal H\)
fixed by both
\[
       P_C=\{s\in O_N:sC=C\}
       \quad\text{and}\quad \iota_C(O_M^{(0)}).
\]

Form a finite rooted tree \(\mathcal T\) with root \(o\) by making the
\(r\) balls of \(\mathcal{D}_N\) the children of \(o\). Below each of these
balls retain \(h\) generations of the \(d\)-ary tree. The leaves are
then identified with the balls in \(V=\mathcal{D}_{N+h}\).
Let \(\Gamma=\operatorname{Aut}(\mathcal T,o)\) be the group of all
automorphisms of this finite tree that fix \(o\)
(Figure~\ref{fig:level-N-children}).

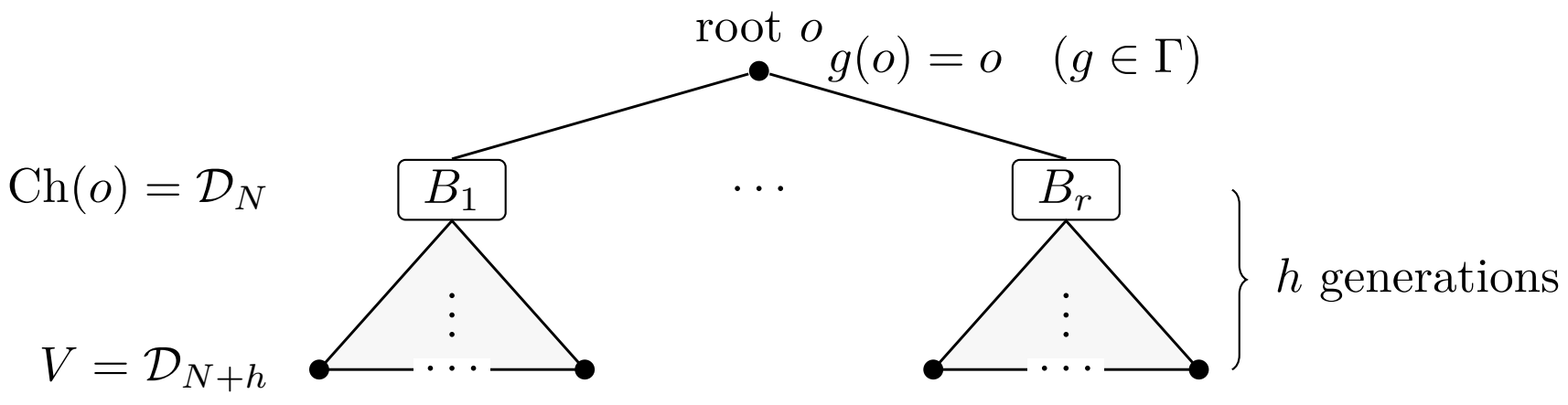
\begin{figure}[H]
\centering
\begin{tikzpicture}[x=1cm,y=1cm,font=\small,
  vertex/.style={circle,fill=black,inner sep=1.45pt},
  ball/.style={draw,rounded corners=1.5pt,fill=white,inner xsep=5pt,inner ysep=2pt},
  branch/.style={line width=.55pt}]
  \node[vertex,label=above:{root \(o\)}] (root) at (0,0) {};
  \node[anchor=west] at (.36,.08) {\(g(o)=o\quad(g\in\Gamma)\)};

  \foreach \i/\pos in {1/-2.22,r/2.22} {
    \node[ball] (b\i) at (\pos,-.86) {\(B_{\i}\)};
    \draw[branch] (root) -- (b\i.north);
    \draw[branch,fill=black!3] (b\i.south)
      -- ({\pos-.96},-2.16) -- ({\pos+.96},-2.16) -- cycle;
    \node at (\pos,-1.66) {\(\vdots\)};
    \node[vertex] at ({\pos-.96},-2.16) {};
    \node[vertex] at ({\pos+.96},-2.16) {};
    \node[fill=white,inner xsep=2pt,inner ysep=0pt] at (\pos,-2.16) {\(\cdots\)};
  }
  \node at (0,-.86) {\(\cdots\)};
  \node[anchor=east] at (-3.40,-.86) {\(\operatorname{Ch}(o)=\mathcal{D}_N\)};
  \node[anchor=east] at (-3.40,-2.16) {\(V=\mathcal{D}_{N+h}\)};
  \draw[decorate,decoration={brace,amplitude=3pt}]
    (3.42,-.86) -- (3.42,-2.16)
    node[midway,right=5pt] {\(h\) generations};
\end{tikzpicture}
\caption{The children of \(o\) are precisely the balls
\(B_1,\ldots,B_r\) in \(\mathcal{D}_N\). Every element of \(\Gamma\) fixes \(o\)
and permutes these children. Each triangle represents a \(d\)-ary
subtree of height \(h\). When \(h=0\), the children are the leaves.}
\label{fig:level-N-children}
\end{figure}

The group \(\Gamma\) permutes the \(r\) subtrees and carries each
onto its image by a rooted isomorphism.
For \(g\in\Gamma\) and each leaf
\([s]\in \mathcal{D}_{N+h}\), let \([t]=g[s]\in \mathcal{D}_{N+h}\) be its image leaf.
We define its lift \(\widetilde g\in O_N\) to be \(\widetilde g(sz)=tz\)
for every infinite suffix \(z\). These lifts form a subgroup
\(\widetilde\Gamma:=\{\widetilde g:g\in\Gamma\}\leq O_N\) because
they preserve suffixes. Conversely, the action of \(O_N\) on the
finite tree has kernel \(K_V=\prod_{B\in V}U_B\): an element fixing
all its leaves restricts on each to a rooted automorphism, and such
restrictions can be chosen independently. Hence
\[ O_N=K_V\rtimes\widetilde\Gamma. \] Set \[ \mathcal K=\mathcal H^{K_V},\qquad u_g=\pi(\widetilde g)|_{\mathcal K}\quad(g\in\Gamma). \] Then \[ \mathcal K^\Gamma=\mathcal H^{O_N}. \] 
Here \(w\in \mathcal K\) because \(K_V\subseteq P_C\).

For \(B\in V\), let \(\pi_B\colon C_\lambda^*(G^{(0)})\to\mathcal B(\mathcal H)\)
be the integrated representation of \(\pi\circ\iota_B\), which is weakly
contained in \(\lambda_{G^{(0)}}\) by Lemma~\ref{lem:restriction}.
If \(x\in pC_\lambda^*(G^{(0)})p\), then
\(\pi_B(x)=\pi_B(p)\pi_B(x)\pi_B(p)\), where \(\pi_B(p)\) is the
projection onto \(\mathcal H^{U_B}\). Thus \(\pi_B(x)\) commutes with
\(\pi(U_B)\). It also commutes with \(\pi(U_{B'})\) for \(B'\in
V\setminus\{B\}\) by disjointness of supports. Averaging over \(K_V\)
therefore shows that \(\pi_B(x)\) commutes with \(p_{\mathcal K}\), the
orthogonal projection onto \(\mathcal K\). On \(\mathcal K\) define
\[
    e^B_{ab}=\pi_B(v_av_b^*)|_{\mathcal K},\qquad 1\leq a,b\leq L .
\]
Lemma~\ref{lem:units} gives the matrix-unit relations, and distinct
leaf families commute because their supporting groups commute.
The identity \(\widetilde g\,\iota_B(t)\,\widetilde g^{-1}
=\iota_{gB}(t)\) for \(t\in G^{(0)}\) gives, after integration,
\(u_g e^B_{ab}u_g^*=e^{gB}_{ab}\).

Finally put \(w'=\pi_C(v_1)w\in \mathcal K\). The invariance under
\(\iota_C(O_M^{(0)})\) gives \(\pi_C(p_{O_M^{(0)}})w=w\). Hence
\(\|w'\|^2=\langle w,\pi_C(v_1^*v_1)w\rangle=\|w\|^2>0\), and
\(e^C_{11}w'=w'\). If \(gC=C\), then \(\widetilde g\in P_C\), so
\(\pi(\widetilde g)w=w\). Every element of \(G_C\) is supported in \(C\),
and \(\widetilde g\) acts identically on \(C\). Hence \(\pi(\widetilde g)\)
commutes with \(\pi(\iota_C(t))\) for every \(t\in G^{(0)}\), and thus
also with \(\pi_C(v_1)\). Thus
\(u_gw'=\pi_C(v_1)\pi(\widetilde g)w=w'\).
Lemma~\ref{lem:orbitaverage} now yields
\(0\ne \mathcal K^\Gamma=\mathcal H^{O_N}\), contradicting
\eqref{eq:vanish-fixed}. This proves simplicity.
\end{proof}

\begin{corollary}\label{lem:corner}
In the one-ball model, let \(p=p_U\) and \(D=pC_\lambda^*(G^{(0)})p\).
Then \(D\) is simple and has no nonzero finite-dimensional representation.
\end{corollary}

\begin{proof}
By Theorem~\ref{thm:simplicity} with \(k=d\), \(C_\lambda^*(G^{(0)})\) is simple.
Its nonzero hereditary subalgebra \(D\) is therefore simple
\cite[II.5.4.1]{Blackadar}. By Lemma~\ref{lem:units}, \(D\) contains a copy
of \(M_L(\mathbb C)\) for every \(L\ge2\), so it is infinite-dimensional.
Thus every nonzero representation of \(D\) is faithful and hence acts on an
infinite-dimensional space.
\end{proof}

\section{Uniqueness of the Plancherel trace}\label{sec:traces}

The key step in proving uniqueness is to show that every densely defined
lower semicontinuous trace \(\tau\) satisfies
\[
 \tau(\lambda_G(f))=0
\]
for every locally constant, compactly supported function \(f\) with
\(f(1_G)=0\). We establish this using the local subgroups associated with
disjoint balls.

Fix a normalization of the left Haar measure \(dg\) on \(G\).
For each compact open subgroup \(L\leq G\), write
\[
    \operatorname{vol}(L)=\int_L dg .
\]

The modular function \(\Delta_G\colon G\to\mathbb R_{>0}\) is a continuous
homomorphism with nontrivial kernel since \(G\) is nonabelian.
Taking \(D=\operatorname{Sym}(d)\) in \cite[Theorem~6.10 and
Corollary~6.11]{CapraceDeMedts} shows that \(G\) is topologically simple.
Hence its closed normal subgroup \(\ker\Delta_G\) equals \(G\), so \(G\)
is unimodular.

\begin{definition}[Plancherel tracial weight]\label{def:plancherel-weight}
By the Plancherel theorem for unimodular groups \cite{Segal}, the Haar
measure \(dg\) determines a faithful normal semifinite trace
\(\widetilde\Phi\) on \(L(G)=\lambda_G(G)''\), characterized by
\[
 \widetilde\Phi\bigl(\lambda_G(a)^*\lambda_G(a)\bigr)
     =\int_G |a(g)|^2\,dg \qquad (a\in C_c(G)).
\]
Its restriction \(\Phi\) to \(\bigl(C_\lambda^*(G)\bigr)_+\) is the \emph{Plancherel tracial
weight} on \(C_\lambda^*(G)\). It is densely defined and lower semicontinuous
\cite[\S2.2, p.~561]{Buss}. We also write \(\Phi\) for its linear
extension to the span of the positive elements on which it is finite.
\end{definition}

\Needspace{7\baselineskip}
Let \(\mathcal H(G)\) be the convolution algebra of locally constant,
compactly supported functions \(G\to\mathbb C\). By
\cite[Appendix~A, p.~573]{JMP}, \(\Phi(\lambda_G(a*b))=(a*b)(1_G)\)
for \(a,b\in C_c(G)\). Each \(f\in\mathcal H(G)\) is \(K_n\)-bi-invariant
for all sufficiently large \(n\), by local constancy and compactness of
its support. Thus \(f=f*h_n\) for \(h_n={\bf1}_{K_n}/\operatorname{vol}(K_n)\),
and the evaluation formula gives
\begin{equation}\label{eq:plancherel-identity}
 \Phi(\lambda_G(f))=f(1_G)\quad(f\in\mathcal H(G)),\qquad
 \Phi(p_L)=\operatorname{vol}(L)^{-1}\quad(L\leq G\text{ compact open}).
\end{equation}
The second identity follows by taking \(f={\bf1}_L/\operatorname{vol}(L)\).
\hypertarget{notation-en}{}The projections \(e_n=p_{K_n}\) form an increasing approximate identity
for \(C_\lambda^*(G)\), since \(e_n\lambda_G(f)e_n=\lambda_G(f)\) eventually for each
\(f\in\mathcal H(G)\) and \(\lambda_G(\mathcal H(G))\) is norm dense in \(C_\lambda^*(G)\).

\begin{definition}[Densely defined lower semicontinuous trace]\label{def:trace}
A trace on \(C_\lambda^*(G)\) here means an additive, positively homogeneous map
\(\tau:\bigl(C_\lambda^*(G)\bigr)_+\to[0,\infty]\) satisfying
\(\tau(x^*x)=\tau(xx^*)\) for \(x\in C_\lambda^*(G)\). It is densely defined if
the positive elements on which it is finite are norm dense in \(\bigl(C_\lambda^*(G)\bigr)_+\), that is, if
\[
       \overline{\{a\in \bigl(C_\lambda^*(G)\bigr)_+ : \tau(a)<\infty\}}^{\|\cdot\|}=\bigl(C_\lambda^*(G)\bigr)_+ .
\]
It is lower semicontinuous if \(\tau(a)\le\liminf_i\tau(a_i)\)
whenever \(a_i\to a\) in norm in \(\bigl(C_\lambda^*(G)\bigr)_+\).
\end{definition}

\begin{definition}[Unique trace property {\cite[Definition~F]{Suzuki}}]\label{def:utp}
A unimodular locally compact group \(H\) has the \emph{unique trace property}
if every nonzero densely defined lower semicontinuous trace on \(C_\lambda^*(H)\)
is a positive scalar multiple of its Plancherel tracial weight.
\end{definition}

\begin{remark}[\textbf{Traces on projection corners}]\label{rem:projection-corners}
A densely defined lower semicontinuous trace \(\tau\) is finite on
every projection \(e\in C_\lambda^*(G)\). Indeed, choose \(b\in \bigl(C_\lambda^*(G)\bigr)_+\) with
\(\tau(b)<\infty\) and \(\|e-b\|<1/2\). Then \(ebe\ge e/2\), so
\[
  \tfrac12\tau(e)\le \tau(ebe)
  =\tau(b^{1/2}eb^{1/2})\le \tau(b)<\infty .
\]
Since \(e\) is the unit of \(eC_\lambda^*(G)e\), the restriction of
\(\tau\) to \(\bigl(eC_\lambda^*(G)e\bigr)_+\) extends linearly to a
bounded positive trace on \(eC_\lambda^*(G)e\) of norm \(\tau(e)\).
These extensions agree on nested corners. We also write \(\tau\) for
the induced linear functional on \(\bigcup_{n\geq1} e_nC_\lambda^*(G)e_n\).
\end{remark}

We say that \(g\in G\) \emph{displaces} a ball \(C\) if \(gC\cap C=\varnothing\).

\begin{lemma}[Vanishing on a displaced ball]\label{lem:trace-vanishing}
Let \(\tau\) be a densely defined lower semicontinuous trace on \(C_\lambda^*(G)\).
If \(C\in \mathcal{D}_n\) and \(g\in G\) satisfy \(gC\cap C=\varnothing\),
then \(\tau(\lambda_G(g)e_n)=0\).
\end{lemma}

\begin{proof}
Work in the universal representation of \(C_\lambda^*(G)\), and let \(u\) denote the
resulting unitary representation of \(G\). Put \(p=e_n\), \(v=u_g\),
\(P=u(m_{U_C})\), and \(N=P\,u(G_C)''P\).
By Lemma~\ref{lem:restriction}, \(u\circ\iota_C\) integrates to a representation
\(\pi_C:C_\lambda^*(G^{(0)})\to u(G_C)''\) with \(\pi_C(p_U)=P\).
Its restriction to \(D=p_U C_\lambda^*(G^{(0)})p_U\) is therefore a unital
\(*\)-homomorphism into \(N\).
If \(N\) had a nonzero type~\(\mathrm I_r\) summand
\(M_r(A)\) with \(r<\infty\) and \(A\) an abelian
von Neumann algebra, projection onto this summand followed by entrywise evaluation
at a character of \(A\) would give a unital representation of \(D\)
on \(\mathbb C^r\), contrary to Corollary~\ref{lem:corner}.
Hence, for every \(m\ge2\), \cite[Lemma~1.2]{Sherman} gives matrix units
\((a_{ij})_{i,j=1}^m\) in \(N\) with \(\sum_i a_{ii}=P\).

Since \(K_n=\prod_{B\in \mathcal{D}_n}U_B\), we have
\[
  p=\prod_{B\in \mathcal{D}_n}u(m_{U_B})\leq P.
\]
Each factor commutes with \(N\), since \(u(m_{U_C})=P\) is the unit of
\(N\) and, for \(B\ne C\), the groups \(U_B\) and \(G_C\) have disjoint
supports. Thus \(pa_{ij}=a_{ij}p\) for all \(i,j\).

As \(C\cap gC=\varnothing\), the groups supported
in \(C\) and \(gC\) commute. Thus every \(b_{ij}=v a_{ij}v^*\) commutes
with every \(a_{k\ell}\). For \(S=\sum_{i,j}a_{ij}v a_{ji}\), the
matrix-unit relations give
\[
 SS^*=\sum_{i,j,k}a_{ij}b_{jk}a_{ki}
     =\sum_{i,j}a_{ii}b_{jj}=P(vPv^*).
\]
The last product is a projection, so \(\|S\|\le1\).

By Remark~\ref{rem:projection-corners}, \(\tau|_{pC_\lambda^*(G)p}\) is a bounded
trace. Let \(\sigma\) be its normal extension to \(\bigl(pC_\lambda^*(G)p\bigr)^{**}=p\bigl(C_\lambda^*(G)\bigr)^{**}p\). It is tracial and
\(\|\sigma\|=\tau(p)\). Put \(x=pvp\) and \(c_{ij}=pa_{ij}\).
Since \(\sum_{i,j}c_{ji}c_{ij}=mp\), traciality gives
\[
 \sigma(pSp)=\sum_{i,j}\sigma(c_{ij}x c_{ji})
            =\sigma\Bigl(x\sum_{i,j}c_{ji}c_{ij}\Bigr)=m\sigma(x).
\]
Choose $\ell \geq n$ with \(K_\ell\subseteq K_n\cap gK_ng^{-1}\). Then \(p,vp\in
e_\ell C_\lambda^*(G) e_\ell\), where traciality gives
\(\tau(vp)=\tau(pvp)=\sigma(x)\). Hence
\[
 |\tau(vp)|\le \frac{\|\sigma\|\,\|pSp\|}{m}\le\frac{\tau(p)}{m}.
\]
Letting \(m\to\infty\) proves the claim.
\end{proof}

\begin{theorem}\label{thm:trace}
Every nonzero densely defined lower semicontinuous trace on
\(C_\lambda^*(N_{d,k})\) is \(c\Phi\) for a unique \(c\in(0,\infty)\).
Thus \(N_{d,k}\) has the unique trace property.

\end{theorem}

\begin{proof}
For \(n\ge1\) put
\[
 \Omega_n=\{g\in G: gC\cap C=\varnothing\text{ for some }C\in \mathcal{D}_n\}.
\]
Each \(\Omega_n\) is a union of cosets \(gK_n\), since \(K_n\)
preserves every \(C\in \mathcal{D}_n\) setwise, and hence is open. Passing to
a child gives \(\Omega_n\subseteq \Omega_{n+1}\). Every \(g\ne1_G\) moves some
point \(x\), and disjoint open neighborhoods of \(x,gx\) give a ball
about \(x\) disjoint from its image. Thus \(\bigcup_n\Omega_n=G\setminus\{1_G\}\).

Let \(\tau\) be such a trace and \(f\in\mathcal H(G)\) satisfy \(f(1_G)=0\).
The compact support of \(f\) misses \(1_G\), so it lies in some \(\Omega_n\).
Increasing \(n\), assume also that \(f\) is right \(K_n\)-invariant.
Then \(f\) is a finite linear combination of functions
\({\bf1}_{gK_n}\) with \(g\in \Omega_n\). Since
\(\lambda_G({\bf1}_{gK_n})=\operatorname{vol}(K_n)\lambda_G(g)e_n\),
Lemma~\ref{lem:trace-vanishing} yields \(\tau(\lambda_G(f))=0\).
For general \(f \in\mathcal H(G) \), subtract \(f(1_G){\bf1}_{K_1}\) to obtain
\[
 \tau(\lambda_G(f))=c f(1_G)=c\Phi(\lambda_G(f)),\qquad
 c=\operatorname{vol}(K_1)\tau(e_1).
\]
The two traces agree on each \(e_n C_\lambda^*(G) e_n\): their restrictions are
bounded by Remark~\ref{rem:projection-corners}, and the compressed functions \(e_n\lambda_G(f)e_n\),
\(f\in\mathcal H(G)\), lie in \(\lambda_G(\mathcal H(G))\) and are dense
in that corner. For \(a\in \bigl(C_\lambda^*(G)\bigr)_+\), the elements
\(a^{1/2}e_n a^{1/2}\) increase to \(a\) in norm. Lower
semicontinuity and traciality imply
\[
 \tau(a)=\lim_n\tau(a^{1/2}e_n a^{1/2})
        =\lim_n\tau(e_n a e_n).
\]
The same formula for \(\Phi\) proves the assertion on \(\bigl(C_\lambda^*(G)\bigr)_+\), with
\(c=0\) giving the zero trace. Formula~\eqref{eq:plancherel-identity}
at \(e_1\) gives uniqueness of the scalar.

\end{proof}

\Needspace{6\baselineskip}

\end{document}